\documentclass[11pt,a4paper]{article}
\usepackage[utf8]{inputenc}
\usepackage[T1]{fontenc}
\usepackage{lmodern}
\usepackage[margin=27mm]{geometry}
\usepackage{amsmath,amssymb,amsthm,mathtools,microtype}
\usepackage{booktabs,array,longtable,graphicx,xcolor,enumitem}
\usepackage[section]{placeins}
\usepackage[authoryear,round]{natbib}
\usepackage{hyperref}
\hypersetup{colorlinks=true,linkcolor=blue!35!black,citecolor=blue!35!black,urlcolor=blue!35!black,bookmarksdepth=2}
\numberwithin{equation}{section}
\theoremstyle{plain}
\newtheorem{theorem}{Theorem}[section]
\newtheorem{proposition}[theorem]{Proposition}
\newtheorem{corollary}[theorem]{Corollary}
\newtheorem{lemma}[theorem]{Lemma}
\theoremstyle{definition}

\newtheorem{remark}[theorem]{Remark}
\newcommand{\E}{\mathbb E}
\newcommand{\Prob}{\mathbb P}
\newcommand{\R}{\mathbb R}
\newcommand{\Hh}{\mathcal H}
\newcommand{\tr}{\operatorname{tr}}
\newcommand{\HS}{\mathrm{HS}}
\newcommand{\Var}{\operatorname{Var}}
\newcommand{\Cov}{\operatorname{Cov}}
\newcommand{\KL}{D_{\mathrm{KL}}}
\newcommand{\TV}{\operatorname{TV}}
\newcommand{\calC}{\mathcal C}
\newcommand{\calR}{\mathcal R}

\newcommand{\hatC}{\widehat C}

\newcommand{\hatP}{\widehat P}
\newcommand{\ip}[2]{\langle #1,#2\rangle}
\newcommand{\norm}[1]{\lVert #1\rVert}
\graphicspath{{figures/}}
\newcommand{\sref}[1]{\csname appendixref@#1\endcsname}
\hypersetup{pdfauthor={Ryad Belhakem},pdftitle={Pooled functional principal components under noisy and random sampling},pdfsubject={Functional covariance, minimax estimation and random sampling}}
\expandafter\def\csname appendixref@cor:v2-revealed-channels\endcsname{Corollary~\ref{cor:v2-revealed-channels}}
\expandafter\def\csname appendixref@ex:v2-noisy-counterexample\endcsname{Remark~\ref{ex:v2-noisy-counterexample}}
\expandafter\def\csname appendixref@prop:v2-energy\endcsname{Proposition~\ref{prop:v2-energy}}
\expandafter\def\csname appendixref@thm:v2-finite-lower\endcsname{Theorem~\ref{thm:v2-finite-lower}}
\expandafter\def\csname appendixref@v2:cor:adaptive-classes\endcsname{Corollary~\ref{v2:cor:adaptive-classes}}
\expandafter\def\csname appendixref@v2:cor:adaptive-dense\endcsname{Corollary~\ref{v2:cor:adaptive-dense}}
\expandafter\def\csname appendixref@v2:cor:near-oracle\endcsname{Corollary~\ref{v2:cor:near-oracle}}
\expandafter\def\csname appendixref@v2:lem:pilot-moment\endcsname{Lemma~\ref{v2:lem:pilot-moment}}
\expandafter\def\csname appendixref@v2:prop:oracle\endcsname{Proposition~\ref{v2:prop:oracle}}
\expandafter\def\csname appendixref@v2:sec:smoothing\endcsname{Section~\ref{v2:sec:smoothing}}
\expandafter\def\csname appendixref@v2:thm:adaptive\endcsname{Theorem~\ref{v2:thm:adaptive}}
\expandafter\def\csname appendixref@v2:thm:amplitudes\endcsname{Theorem~\ref{v2:thm:amplitudes}}
\expandafter\def\csname appendixref@v2:thm:finite-upper\endcsname{Theorem~\ref{v2:thm:finite-upper}}
\title{Pooled functional principal components\\under noisy and random sampling}
\author{Ryad Belhakem}
\date{11 December 2026}
\begin{document}
\maketitle
\begin{abstract}
We study how to estimate a common covariance and its leading functional
principal component from groups of Gaussian curves observed with noise.
Each observation contains several correlated curves, and the groups may
differ in their size, dependence and measurement accuracy. In a known
functional span, we identify the effective information in each group and
prove matching upper and lower bounds. The resulting pooling rule accounts
for both channel dependence and measurement noise. We then study how
observation times affect estimation for general functions. A common grid
leaves a temporal approximation error even when many curves are available;
independently redrawn grids can remove this obstruction. For fixed sparse
sampling with positive noise, upper and lower bounds agree in their
polynomial rate, with a remaining logarithmic gap. In specified dense
regimes, the rate is determined by latent replication. Reproducible
simulations show when pooling helps and why a method with a sharper
worst-case bound need not perform best at a particular covariance.
\end{abstract}
\noindent\textbf{Keywords:} adaptive pooling; covariance estimation; functional principal components; measurement noise; minimax estimation; random design.
\medskip
\section{Introduction}\label{main:sec:introduction}

Functional principal component analysis estimates the main modes of
variation of random curves. When several datasets share the same functional
covariance, pooling them can improve estimation. The appropriate weight of
each dataset depends on more than its number of observations: curves
recorded together can be correlated, measurement accuracy can vary, and
the available observation times can leave parts of the domain poorly
covered.

A recording from several sensors gives a useful example. Each recording
contains one curve per sensor. Weakly dependent sensors supply more
replication than sensors recording the same latent curve. However, if all
sensors use the same observation times, adding sensors does not fill the
gaps between those times. This distinction between replication and temporal
coverage is the organizing principle of the paper.

We study a Gaussian model in which each data group has its own channel
covariance and noise level, while sharing a common functional covariance.
The channel covariances are unknown. We first work in a known functional
span, where temporal approximation is absent. Matching upper and lower
bounds identify how sample size, channel dependence and noise determine
the value of each group. This leads to an explicit pooling rule. Independent
pilot observations can also be used to estimate the optimal scalar
weights.

We then allow general functions observed on finite grids. For noiseless
observations on a common regular grid or one shared random grid, the
minimax risk separates into a sampling term and a temporal approximation
term. When a new grid is drawn for each observation, products at distinct
times give unbiased estimates of projected covariance coefficients. A
multiscale construction improves the upper rate for sparse sampling. Its
upper and lower bounds agree in the power of sample size, but a
logarithmic gap remains. We also identify sufficient dense regimes in
which temporal sampling no longer determines the rate.

\paragraph{Relation to previous work.}
Partial traces and separability are established tools for functional
covariance analysis
\citep{Aston2017,Masak2023,MasakPanaretos2023}.
Kronecker covariance estimation and its information properties are studied
by \citet{LintonTang2022,McCormackHoff2025}; \citet{Franks2026} study
matrix and tensor normal likelihood estimation under different losses.
Our finite-span results concern noisy observations from heterogeneous
groups with unknown, trace-normalized channel covariances. The resulting
minimax information formula is specific to this experiment and parameter
class.

For discretely observed functions, \citet{Belhakem2025} study minimax FPCA
on a common noisy grid, and \citet{Koltchinskii2016} study covariance
estimation in white noise. Random-design methods include
\citet{Cai2026,Wang2025,Golovkine2025}. Their regularity assumptions,
observation models and losses differ from ours: for example, the
independent-design upper result of \citet{Cai2026} assumes Sobolev order
greater than one, whereas we impose an upper bound on mean-square
increments with exponent at most one. Our results describe the interaction
between temporal design and heterogeneous channel information in this
model. They do not give a general minimax formula for every noisy sparse
design.

\paragraph{Reading guide.}
Section~\ref{main:sec:model} defines the model and losses.
Section~\ref{main:information} gives the finite-span pooling result.
Sections~\ref{main:sec:common} and~\ref{main:sec:fresh} explain the effect
of common and independently redrawn grids. The remaining sections discuss
extensions, simulations and open questions. Exact constants, subsidiary
results and full proofs are collected in the appendices.
\section{Data and estimation target}\label{main:sec:model}

We observe $J$ data groups. Group $j$ contains $n_j$ independent
observations, each consisting of $q_j$ curves, called \emph{channels}.
For example, one observation could be a recording from several sensors,
with one curve per sensor. Channels in the same observation may be
correlated; different observations are independent, including across
groups. A curve takes values in $\R^D$, with $D=1$ for scalar curves.

All latent observations are centered Gaussian. Their common functional
covariance $C$ acts on $L^2([0,1];\R^D)$ and has kernel $K$. Dependence
between channels is described by an unknown matrix $A_j$:
\[
 \Cov\{X_{ia}^j(s),X_{ib}^j(t)\}=(A_j)_{ab}K(s,t).
\]
Thus channels share a covariance shape over time, up to scale. This is
the separability assumption, written $A_j\otimes C$. We assume
\begin{equation}\label{main:eq:Aclass}
 A_j\succeq0,\qquad \tr A_j=1,\qquad
 \tr(A_j^2)\leq k_j^{-1},\qquad k_j\in\{1,\ldots,q_j\}.
\end{equation}
The normalization fixes the expected total squared $L^2$ norm of one
multichannel observation at $\tr C$. The supplied $k_j$ is a lower bound
on the effective count $1/\tr(A_j^2)$, rather than the number of channels
or the rank of $A_j$. Independent channels with equal variance have
effective count $q_j$; identical channels have effective count one.

\paragraph{Known coefficients.}
First suppose that all curves lie in a known orthonormal span of fixed
dimension $d\geq2$. We observe coefficient matrices
\begin{equation}\label{main:eq:coeff}
 Y_i^j\in\R^{q_j\times d},\qquad
 \Cov(\operatorname{vec}Y_i^j)=A_j\otimes C+\nu_jI_{q_jd}.
\end{equation}
Rows represent channels and columns represent basis coefficients;
vectorization is row-major. The noise variance $\nu_j\geq0$ is known,
and $\tau_0\leq\tr C\leq V$, with fixed $0<\tau_0\leq1\leq V$.
Appendix~\ref{subsec:v2-finite-model} gives the exact sampling-orthogonality
condition under which noisy grid data reduce to this experiment with
$\nu_j=\sigma_j^2/p_j$. This reduction is not assumed for an estimated
basis or an arbitrary random grid.

\paragraph{Sampled curves.}
For general functions, a continuous reference process $Z$ with covariance
$C$ satisfies
\begin{equation}\label{main:eq:regularity}
 \sup_t\E\norm{Z(t)}^2\leq V,\qquad
 \E\norm{Z(t)-Z(s)}^2\leq L|t-s|^{2\alpha},\qquad
 \tr C\geq\tau_0>0,
 \quad 0<\alpha\leq1.
\end{equation}
Here $V$ bounds pointwise total variance and $\alpha$ controls smoothness.
We observe each multichannel curve at $p_j$ times, with
$N(0,\sigma_j^2)$ errors in each scalar coordinate. Noise variances are
known. Errors are independent of one another, the times and the latent
curves; random times are independent of the latent curves. All channels
and coordinates within one observation use the same times.
We distinguish three designs:
\begin{enumerate}[itemsep=1pt,topsep=3pt]
\item \emph{Regular common grid:} every observation uses the same $p$
equally spaced times $(\ell-1)/p$, $\ell=1,\ldots,p$.
\item \emph{Shared random grid:} $p$ independent uniform times are drawn
once and used for every observation.
\item \emph{Fresh random grids:} $p_j$ independent uniform times are
drawn independently for each observation in group $j$.
\end{enumerate}
Parameters are fixed before the times are drawn; random-design risks
average over the times. The functional lower bounds use the fixed class
thresholds in~\eqref{eq:richness}, which ensure that the testing families
belong to the class. The effective replication count is
\begin{equation}\label{main:eq:counts}
 M=\sum_jn_jk_j.
\end{equation}

\paragraph{Losses and rate notation.}
We estimate $C$ in squared Hilbert--Schmidt norm and its leading rank-one
projector $P_1(C)$ in the same norm. For matrices in an orthonormal basis,
this is exactly squared Frobenius norm, denoted $\norm{\cdot}_F^2$.
Write $\mathcal R_C$ and $\mathcal R_P$ for the infima over estimators
of the corresponding worst-case expected losses. Projector results
assume a fixed positive eigengap; matching lower
bounds use $\lambda_1(C)-\lambda_2(C)\geq\delta$ with
$0<\delta\leq1/2$.

The symbols $\lesssim$ and $\asymp$ suppress multiplicative constants,
independent of the parameters allowed to vary in the stated result.
Functional comparisons fix $D,V,L,\alpha,\tau_0$ and the positive gap;
known-span comparisons fix $d,V,\tau_0$ and the gap, while allowing
$J,n_j,q_j,k_j,\nu_j$ to vary.
We use $\Pi_V$ for positive, norm-bounded clipping: remove negative
eigenvalues, then rescale if the Hilbert--Schmidt norm exceeds $V$.
This cannot increase covariance loss. Its formula and the projector
perturbation bound are given in~\eqref{eq:v2-clipping}--\eqref{eq:projector}.
\section{Optimal pooling in a known span}\label{main:information}

We first study the coefficient model~\eqref{main:eq:coeff}, so that
reconstruction of a curve from its observation times is not yet an issue.
For each observation, sum the channel outer products and subtract the
known noise contribution:
\begin{equation}\label{main:eq:pooled-statistic}
 T_i^j=(Y_i^j)^\top Y_i^j-q_j\nu_jI_d,
 \qquad \overline T_j=\frac1{n_j}\sum_iT_i^j.
\end{equation}
Both are $d\times d$ matrices. Because $\tr A_j=1$, their expectations
equal $C$. We therefore estimate $C$ by a weighted average
$\widetilde C_w=\sum_jw_j\overline T_j$, with $\sum_jw_j=1$.

\paragraph{The best scalar weights.}
Let $v_j=\E\norm{T_i^j-C}_F^2$ be the variance of one observation's
matrix statistic. For deterministic weights, independence gives
\begin{equation}\label{main:exact-risk}
 \E\norm{\widetilde C_w-C}_F^2
 =\sum_j\frac{w_j^2v_j}{n_j},
 \qquad
 w_j^*=\frac{n_j/v_j}{\sum_\ell n_\ell/v_\ell}.
\end{equation}
Thus the optimal scalar weight is inversely proportional to the variance
$v_j/n_j$ of a group average. The oracle weights use unknown population
quantities. Isserlis's Gaussian fourth-moment identity
\citep{Isserlis1918} computes $v_j$ explicitly: products of four entries
of $Y_i^j$ reduce to products of their covariances. The formula and the
calculation are in Proposition~\ref{v2:prop:oracle} and
Appendix~\ref{v2:app:upper}. Clipping the resulting matrix by $\Pi_V$
can only decrease its covariance loss.

\paragraph{A feasible rule and its minimax rate.}
Under the channel constraint~\eqref{main:eq:Aclass}, the single-observation
variance is bounded, up to fixed constants, by
$k_j^{-1}+\nu_j+q_j\nu_j^2$. The terms represent latent sampling,
signal--noise interaction and pure-noise error. They lead to the
information quantity
\begin{equation}\label{main:information-index}
 H=\sum_j\frac{n_j}{k_j^{-1}+\nu_j+q_j\nu_j^2}.
\end{equation}
Unlike the oracle weights, the weights proportional to the summands in
$H$ use only the supplied channel bounds and known noise levels.

\begin{theorem}[Matching finite-span bounds]\label{main:finite-minimax}
In~\eqref{main:eq:coeff}, with fixed $d,V,\tau_0$, the covariance minimax
risk satisfies
\[
 \mathcal R_C\asymp 1\wedge H^{-1}.
\]
On the subclass with fixed leading eigengap at least
$0<\delta\leq1/2$, the covariance and leading-projector minimax risks
both have this order. A pooled estimate with weights
$w_j\propto n_j/(k_j^{-1}+\nu_j+q_j\nu_j^2)$, followed by $\Pi_V$,
attains the upper bound. The constants are independent of
$J,n_j,q_j,k_j,\nu_j$. The same worst-case orders hold if the channel
matrices $A_j$ are revealed to the estimator.
\end{theorem}

\paragraph{Why the upper and lower bounds agree.}
For the upper bound, substitute the variance bound into
\eqref{main:exact-risk}; the chosen weights give risk of order $H^{-1}$.
Clipping also bounds the loss by a fixed constant. The fixed eigengap
transfers the covariance bound to the leading projector.
For the lower bound, rotate a two-dimensional covariance by a small
angle and choose a flat channel spectrum of rank either $k_j$ or $q_j$
in each group. Selecting the harder rank for that group's noise level
bounds the total Kullback--Leibler divergence by a constant times $H$
times the squared angle. A two-point testing argument gives the matching
order. The channel
matrices are the same under both alternatives, so revealing them does not
remove this difficulty. Complete bounds are in
Theorem~\ref{v2:thm:finite-upper}, Theorem~\ref{thm:v2-finite-lower} and
Corollary~\ref{cor:v2-revealed-channels}.

\paragraph{Interpretation.}
Without noise, $H=M=\sum_jn_jk_j$: independent channel replication
improves the rate. With noise, the term $q_j\nu_j^2$ matters because
the normalization holds total signal variance fixed while noise is
added in every channel. A large channel count alone need not yield
large information; Remark~\ref{ex:v2-noisy-counterexample} gives an
explicit example. This comparison differs from adding channels while
keeping each channel's signal variance unchanged.

The theorem is uniform over the allowed channel matrices. Knowing a
particular $A_j$ may improve pointwise efficiency even though it does not
change this worst-case order. Adding an independent data group adds a
nonnegative term to $H$; poor performance from pooling can instead arise
from assigning too much weight to a noisy group.
\section{A common grid leaves a reconstruction error}
\label{main:sec:common}

More observations reduce sampling error, but they do not fill gaps in a grid
that every observation reuses. This leads to two separate terms in the
functional estimation rate. Recall the effective replication count
$M=\sum_j n_jk_j$.

\begin{theorem}[Noiseless common grids]\label{main:thm:common}
Under the model of Section~\ref{main:sec:model} and the lower-bound class
conditions in \eqref{eq:richness}, suppose every observation uses the same
$p$ times and there is no measurement noise. The times may form the regular
grid, or may be drawn independently and uniformly once and then reused.
For either design,
\begin{equation}\label{main:eq:commonrate}
 \mathcal R_C\asymp M^{-1}+p^{-2\alpha},
 \qquad
 \mathcal R_P\asymp M^{-1}+p^{-2\alpha}.
\end{equation}
The projector statement assumes the fixed positive eigengap specified in the
model. For the shared random grid, the risk averages over the grid as well as
the observations.
\end{theorem}

The term $M^{-1}$ is the cost of estimating a covariance from finitely many
curves. The term $p^{-2\alpha}$ is the cost of reconstructing curves between
observed times. In particular, increasing the number of observations while
keeping this common grid fixed cannot make the worst-case error vanish.

\paragraph{An estimator attaining the upper bound.}
Reconstruct each curve by a piecewise constant function: use the observed value
on each elementary interval of a regular grid, and the nearest observed value
on a random grid. Sum curve outer products within each multichannel
observation, average over observations within each group, and combine the group
estimates with weights $w_j=n_jk_j/M$. The covariance calculation from the
previous section bounds sampling error by a constant times $M^{-1}$. The
increment condition bounds reconstruction error by a constant times
$p^{-2\alpha}$. For a random grid, the relevant quantity is the integrated
distance to the nearest observed time. Its expected order gives the same
reconstruction rate. Explicit bounds are in
Corollary~\ref{v2:cor:dense} and Theorem~\ref{shared:main}.

\paragraph{Why both terms are necessary.}
Even if complete curves were revealed, a flat rank-$k_j$ channel covariance
leaves only $M$ independent latent coefficient vectors; a two-point covariance
comparison gives the $M^{-1}$ lower bound. On a regular grid, different smooth
functions can agree at every observed time. On a shared random grid, fixed
localized perturbations remain indistinguishable whenever the grid misses
their support. These constructions give the $p^{-2\alpha}$ lower bound. The
alternatives are fixed before the random grid is drawn; see
Theorem~\ref{thm:v2-noiseless-lower}, Corollary~\ref{lower:latent} and
Theorem~\ref{lower:coverage}.

\paragraph{Adding measurement noise.}
On a regular grid, averaging nearby measurements trades reconstruction bias
against noise. Theorem~\ref{v2:thm:binned} gives the full bound and the group
weights at each resolution. Under the sufficient noise condition
\eqref{v2:eq:dense-condition}, Corollary~\ref{v2:cor:dense} recovers the order
in \eqref{main:eq:commonrate}; the noiseless lower bounds still apply.
Outside that regime the upper and lower bounds need not match. This noisy
result concerns the regular grid; the noisy shared-random-grid problem is not
settled here.
\section{Fresh grids accumulate information across time}
\label{main:sec:fresh}

When each multichannel observation has its own independent uniform grid,
new observations also bring new time locations. Covariance can then be
estimated consistently with a fixed number of times per observation, provided
there are at least two. Our estimator pools products measured at distinct
times within the same observation. Channels still share their observation's
times, so adding channels does not create new locations.

\subsection{Estimating covariance from pairs of times}
For clarity, consider one group of $n$ observations, $q$ scalar curves per
observation and $p\geq2$ times per observation. Let $Y_{i\ell}\in\R^q$ contain
the noisy channel values at time $T_{i\ell}$. Use the normalized indicators of
$m$ equal-width bins as basis functions, collected in $\phi(t)\in\R^m$.
An estimate of the covariance coefficients is
\begin{equation}\label{main:eq:pair}
 \widetilde C_m=
 \frac{1}{np(p-1)}\sum_{i=1}^n\sum_{\ell\ne h}
 (Y_{i\ell}^{\top}Y_{ih})\,
 \phi(T_{i\ell})\phi(T_{ih})^{\top}.
\end{equation}
The channel inner product combines the $q$ curves, and the outer product of
basis vectors records the two observation times. Both orders of every pair
are included, so the estimate is symmetric.

Let $P_m$ denote projection onto this histogram span. Independent centered
errors at distinct times have zero cross-product mean, and integration over
the fresh uniform times gives
$\E\widetilde C_m=P_mCP_m$, identifying operators with their coefficient
matrices. Thus measurement noise affects variance but creates no bias in
\eqref{main:eq:pair}. The resolution $m$ can exceed $p$: coefficients are
learned by pooling pairs from different observations.

After positive norm-bounded projection, the covariance risk satisfies
\begin{equation}\label{main:eq:pairbound}
 \E\norm{\widehat C_m-C}_{\HS}^2
 \lesssim m^{-2\alpha}+\frac{m^2}{n}
\end{equation}
when $p,q,k$ and the noise and regularity parameters are fixed. Balancing
these terms gives the upper rate $n^{-\alpha/(\alpha+1)}$.
The construction and the exact bounds for several unequal groups and
vector-valued curves are in Theorem~\ref{pair:pooled}; its weights retain the
dependence on each group's noise, channel information and grid size.

\subsection{A sharper sparse rate, with a logarithmic gap}
The preceding estimate retains a square block of covariance coefficients.
For a worst-case bound, one can retain fewer interactions by using a Haar
basis. Keep interactions between levels $\ell$ and $h$ only when
$\ell+h\leq r$, where level zero contains the constant function. Smoothness
and positivity of the covariance control the discarded interactions. The
number retained is of order $(r+1)2^r$, rather than $2^{2r}$. Apply this
selection to the pair estimate before the final positivity and norm projection.

For fixed $p\geq2$ and the other model parameters, the resulting estimate
satisfies
\begin{equation}\label{main:eq:haarbound}
 \E\norm{\widehat C_r-C}_{\HS}^2
 \lesssim (r+1)\left(2^{-2\alpha r}+\frac{2^r}{n}\right).
\end{equation}
The two terms are squared approximation bias and sampling variance. Choosing
$r=\lfloor\log_2 n/(2\alpha+1)\rfloor$ yields the following comparison.

\begin{theorem}[Fixed sparse sampling]\label{main:thm:haar}
Consider one group with fixed $p\geq2$, fixed $q,k,D$, fixed regularity
parameters $0<\alpha\leq1,V,L$, and fixed strictly positive measurement-noise
variance. Under the lower-bound class conditions in \eqref{eq:richness},
\begin{equation}\label{main:eq:sparserate}
 n^{-2\alpha/(2\alpha+1)}
 \lesssim\mathcal R_C(n)
 \lesssim(1+\log n)n^{-2\alpha/(2\alpha+1)}.
\end{equation}
The same bounds hold for $\mathcal R_P(n)$ at a fixed positive eigengap.
\end{theorem}

The lower bound embeds a nonparametric regression problem inside a rank-one
covariance model: even after revealing latent channel amplitudes, noisy
observations cannot distinguish nearby smooth alternatives too accurately.
The upper and lower bounds therefore have the same polynomial power, but
whether the logarithmic factor is necessary remains open. The upper bound
also holds without measurement noise; the displayed matching polynomial
lower bound requires positive noise. Complete arguments are in
Corollary~\ref{hc:fixedp} and Theorem~\ref{lower:regression}.

\begin{proposition}[One time per observation]\label{main:prop:one}
Under the lower-bound class conditions in \eqref{eq:richness}, if every
observation contains only one time shared across all its channels, the
covariance and leading-projector minimax risks remain bounded away from zero,
regardless of the number of observations and channels.
\end{proposition}

Two distinct rank-one covariances can have identical
pointwise variances and hence identical one-time Gaussian laws. Their
between-time covariances and leading eigenfunctions differ. This gives a
positive lower bound for both risks; Proposition~\ref{lower:onepoint} gives
the explicit construction. Observing several channels at that same time does
not resolve this ambiguity.

\subsection{Recovering the full-curve rate with dense grids}
For noiseless fresh grids, nearest-neighbor reconstruction and weights
$w_j=n_jk_j/M$ give
\begin{equation}\label{main:eq:freshNN}
 \E\norm{\widehat C_{\rm NN}-C}_{\HS}^2
 \lesssim M^{-1}+\sum_jw_jp_j^{-2\alpha}.
\end{equation}
Consequently, a weighted reconstruction term of order $M^{-1}$ gives the
matching minimax rate $M^{-1}$. A sufficient condition is
$\min_jp_j\gtrsim M^{1/(2\alpha)}$
(Corollary~\ref{shared:fresh-dense}). With measurement noise, the pair
estimator attains the same rate under the sufficient conditions
\eqref{pair:dense-condition} in Corollary~\ref{pair:dense}. The full-curve
lower bound in Corollary~\ref{lower:latent} applies in both cases.

These are sufficient dense regimes, not a sharp description of the transition
from sparse to dense sampling. The appendices also give lower bounds and
upper bounds for unequal group sizes, grids and noise levels; they do not
establish a single matching minimax formula for all such combinations.
\section{Estimating weights and allowing unequal scales}\label{main:adaptation}

\paragraph{Learning the pooling weights.}
The unknown $v_j$ can be estimated without estimating $A_j$. Reserve an
independent pilot sample in each group and average half the squared
Frobenius distance between pairs of its matrix statistics. This quantity
has expectation $v_j$. A median-of-means construction controls relative
error, after which the remaining observations are pooled with weights
proportional to their sample counts divided by the estimated variances.

Theorem~\ref{v2:thm:adaptive} gives the pilot budget and the precise
oracle inequality. Its comparison uses an oracle with the \emph{same
remaining estimation sample}; pilot observations are not reused in that
average. The certified pilot budget can be substantial. In the known-span
model, the per-group sample-size requirements and shrinking failure
probability of Corollary~\ref{v2:cor:adaptive-classes} give the rate
$1\wedge H^{-1}$ without supplied $k_j$. The oracle inequality also
applies to deterministic reconstructions after adding their approximation
error. Random-grid mixtures require a further moment argument before the
same pilot certificate can be claimed.

\paragraph{Unequal total variances.}
In the known-span model, the common-shape extension allows signal
covariance $s_jA_j\otimes F$, where $\tr F=1$ and unknown $s_j$ lie
between fixed known positive bounds. A pooled estimate, normalized by a
stabilized estimate of its trace, attains the same minimax order
$1\wedge H^{-1}$ for $F$ and its leading projector at a fixed positive gap
(Theorem~\ref{v2:thm:amplitudes}). This concerns covariance shape in a
known span; it neither asserts the exact scalar-weight oracle for this
ratio estimator nor extends the result to general sampled curves.
\section{Discussion}\label{main:sec:discussion}

The matched results cover a known functional span and noiseless common
grids, together with the specified dense regimes. For sparse fresh grids
with positive noise, the upper and lower bounds agree only in their
polynomial power. Determining whether the remaining logarithmic factor
can be removed is the main open theoretical question.

Other unresolved cases include general heterogeneous sparse rates, sparse
noiseless rates, noisy shared grids and sharp transitions between sparse
and dense sampling. The noisy regular-grid upper and lower bounds need
not match outside the sufficient regime stated in the appendices.
The pilot guarantee applies to Gaussian coefficient statistics and
deterministic reconstructions; extending it to random-grid mixtures
requires an additional moment argument.

The model also assumes a shared separable covariance, centered independent
observations, independent observation times and known measurement-noise
variances. Unknown means or noise levels, dependence between observations,
asynchronous channels, informative sampling and approximate separability
are outside the proved results. These are limits of the present theorems,
not statements that the broader literature has no results on those topics.

\section*{Acknowledgments}
\addcontentsline{toc}{section}{Acknowledgments}
\paragraph{Statement on AI use}
ChatGPT (OpenAI) assisted with development and cross-checking of mathematical
arguments, literature searches, computational implementation and verification,
drafting and reorganization of the manuscript, and editorial and typesetting
tasks. This included proof construction and exposition.
\par
\clearpage
\section*{Proofs and technical details}
\label{appendix:start}
\addcontentsline{toc}{part}{Proofs and technical details}
The following appendices give the exact constants, full assumptions,
estimator specifications and proofs behind the main results. They also
contain the complete numerical protocols. The main text uses rate notation
to keep the statistical conclusions separate from these calculations.
\setcounter{section}{0}
\setcounter{figure}{0}
\setcounter{table}{0}
\renewcommand{\thesection}{A\arabic{section}}
\renewcommand{\thefigure}{A\arabic{figure}}
\renewcommand{\thetable}{A\arabic{table}}
\renewcommand{\theHsection}{appendix.\arabic{section}}
\renewcommand{\theHfigure}{appendix.\arabic{figure}}
\renewcommand{\theHtable}{appendix.\arabic{table}}
\section{Experiments, parameter classes and losses}\label{sec:v2-model}
\subsection{Channel factors and independent arrays}
Group $j\in\{1,\ldots,J\}$ contains $n_j$ independent arrays with $q_j$ channels. An array is one multichannel observation; each of its rows is a curve. Arrays are independent within and across groups. Rows of an array may be correlated. Define
\begin{equation}\label{eq:v2-Aclass}
\mathcal A(q,k)=\{A\in\R^{q\times q}:A\succeq0,\ \tr A=1,\ \tr(A^2)\leq1/k\},
\qquad 1\leq k\leq q.
\end{equation}
The specified $k$ is an integer; it is a class constraint available to procedures that use it. The actual effective-channel count is
\[
q_{\mathrm{eff}}(A)=\frac{(\tr A)^2}{\tr(A^2)}=\frac1{\tr(A^2)}\geq k.
\]
This quadratic effective count differs from the often used ratio $\tr A/\norm A_{\mathrm{op}}$. It need not equal $\operatorname{rank}(A)$. If $P$ is a rank-$r$ orthogonal projector, then $P/r\in\mathcal A(q,k)$ for every $r\geq k$. No channel covariance is assumed to be known, diagonal, sparse or invertible.

\subsection{A known finite functional span}\label{subsec:v2-finite-model}
Let $d\geq2$ and let $\psi_1,\ldots,\psi_d$ be a known orthonormal family in a functional Hilbert space, and identify a covariance supported on its span with a positive semidefinite $d\times d$ matrix $C$. Initially, the observed coefficient matrix $Y_i^j\in\R^{q_j\times d}$ has centered Gaussian law with row-major covariance
\begin{equation}\label{eq:v2-finite-model}
\Cov(\operatorname{vec}Y_i^j)=A_j\otimes C+\nu_jI_{q_jd},
\qquad A_j\in\mathcal A(q_j,k_j),\quad \nu_j\geq0.
\end{equation}
The noise levels are known and may differ between groups. The covariance class is $C\succeq0$, $\tr C\leq V$, with $V\geq1$. A positive lower trace bound $\tr C\geq\tau_0$, $0<\tau_0\leq1$, may be imposed without changing the displayed lower constructions. For leading-projector loss we additionally assume $\lambda_1(C)-\lambda_2(C)\geq\delta>0$; the matching lower theorem takes $0<\delta\leq1/2$. The finite-basis minimax equivalences hold with $d,V,\delta$ controlled, while $J,n_j,q_j,k_j,\nu_j$ may vary.

This coefficient experiment can arise exactly from grid observations. For scalar functions, let $\Phi_j$ have entries $(\Phi_j)_{h\ell}=\psi_\ell(t_{jh})$ and suppose
\begin{equation}\label{eq:v2-discrete-orthogonality}
\frac1{p_j}\Phi_j^\top\Phi_j=I_d.
\end{equation}
If the signal is in the known span and raw grid errors are independent $N(0,\sigma_j^2)$, the coefficients $Y_i^j=O_i^j\Phi_j/p_j$ have~\eqref{eq:v2-finite-model} with $\nu_j=\sigma_j^2/p_j$. The orthogonal residual of $O_i^j$ contains only parameter-independent Gaussian noise and is independent of these coefficients. Thus the reduction is exact. A finite Fourier family on an adequately resolved regular grid provides an example. Without a known span and condition~\eqref{eq:v2-discrete-orthogonality}, the finite-basis theorem cannot be invoked by simply treating a fitted basis as known.

\subsection{The nonparametric functional experiment}\label{subsec:v2-functional-model}
Let $\Hh_D=L^2([0,1];\R^D)$. A centered continuous Gaussian process $Z$ has covariance $C$ and satisfies
\begin{align}
\sup_{t\in[0,1]}\E\norm{Z(t)}^2&\leq V,\label{eq:v2-variance}\\
\E\norm{Z(t)-Z(s)}^2&\leq L|t-s|^{2\alpha},\qquad 0<\alpha\leq1,\label{eq:v2-increments}\\
\tr C&\geq\tau_0>0.\label{eq:v2-trace}
\end{align}
Write $\calC_\alpha(V,L,\tau_0)$ for this class and add a superscript $\delta$ for a leading gap at least $\delta$. Its elements obey $\tr C\leq V$. The covariance of a latent array in $\R^{q_j}\otimes\Hh_D$ is $A_j\otimes C$. In coordinates, for functional components $u,v$ and channels $a,b$,
\[
\Cov\{X^j_{ia,u}(s),X^j_{ib,v}(t)\}=(A_j)_{ab}K_{uv}(s,t),
\]
where $K$ is the kernel of $C$. All components are observed at $t_h=h/p$, $h=0,\ldots,p-1$, with independent $N(0,\sigma_j^2)$ errors in group $j$. All errors are independent of all signals. The regular-grid results use this common grid and known, possibly group-specific noise variances.

Noisy histograms retain $Dp$ functional coefficients, unlike the known $d$-mode experiment. Section~\ref{v2:sec:smoothing} constructs a coarser representation with $Dm$ coefficients, $1\leq m\leq p$, while preserving coefficient-noise variance $\sigma_j^2/p$ in group $j$.

\subsection{Random observation designs and lower-bound classes}
The same latent functional class is used for both random designs. For reference,
\begin{equation}\label{eq:class}
 \sup_t\E\norm{Z(t)}^2\leq V,\qquad
 \E\norm{Z(t)-Z(s)}^2\leq L|t-s|^{2\alpha},\qquad 0<\alpha\leq1.
\end{equation}
The functional lower constructions use
\begin{equation}\label{eq:richness}
 V\geq3,\quad L\geq8\pi^2,\quad 0<\tau_0\leq1,\quad
 \tr C\geq\tau_0,\qquad 0<\delta\leq1/2.
\end{equation}
The gap condition applies to projector classes. Every functional lower
alternative used below has trace one and a leading gap at least one half.

For a fresh grid, array $(i,j)$ has $p_j$ iid uniform times $T^j_{i\ell}$,
shared by all its channels and coordinates. Grids are independently redrawn
across arrays. We observe those times and
\begin{equation}\label{eq:observation}
 Y^j_{ia,d,\ell}=X^j_{ia,d}(T^j_{i\ell})+\varepsilon^j_{ia,d,\ell},
 \qquad \varepsilon^j_{ia,d,\ell}\sim N(0,\sigma_j^2).
\end{equation}
For a shared random grid, set every $p_j=p$ and draw one iid uniform vector
$(T_1,\ldots,T_p)$ to be used by every array and group. All times are
independent of the latent arrays and errors. The parameters are deterministic
and fixed before drawing the design. These two experiments are distinct;
conditioning on the design does not make their unconditional averaging laws
interchangeable.

Write $\calR_C,\calR_P$ for minimax expected squared HS covariance and
leading-projector risks over the specified experiment. Random-design expectations
include the times. The principal counts are
\begin{equation}\label{eq:counts}
 M=\sum_jn_jk_j,\quad N_{\rm time}=\sum_jn_jp_j,\quad
 \nu_j=\sigma_j^2/p_j,\quad
 H=\sum_j\frac{n_j}{k_j^{-1}+\nu_j+q_j\nu_j^2}.
\end{equation}
Here $N_{\rm time}$ counts independent draws only for fresh grids. The shared
experiment has $p$ distinct random draws. If every group has positive noise,
put $S=\sum_jn_jp_j/\sigma_j^2$; otherwise set $S=\infty$ and omit its
positive-noise lower term. The use of $\nu_j$ in lower comparisons is not an
assertion of exact grid-to-coefficient equivalence.

Noise levels are used in diagonal corrections and explicit proxy weights.
The fresh-grid off-diagonal statistic itself needs no noise-bias subtraction.
Unknown means, informative times, asynchronous channel grids and dependence
between arrays are not included in the following results.

\subsection{Losses, projection and normalization}
Covariance loss is squared Hilbert--Schmidt norm; in an orthonormal finite basis it equals squared Frobenius norm. Let $P_1(C)$ be the rank-one orthogonal projector onto the leading eigenfunction. Its loss is $\norm{\hatP-P_1(C)}_{\HS}^2$, which is at most two and is equivalent within a factor two to sign-invariant squared eigenfunction loss.

For a self-adjoint estimate $B$, define
\begin{equation}\label{eq:v2-clipping}
\Pi_V(B)=B_+\min\{1,V/\norm{B_+}_{\HS}\},
\end{equation}
with value zero when $B_+=0$. Here $B_+$ is the spectral positive part: negative eigenvalues are replaced by zero while eigenvectors are retained. This is the metric projection onto the closed convex set of positive Hilbert--Schmidt operators with norm at most $V$. It contracts distance to every covariance in our classes. A leading vector is selected from the raw finite matrix before truncation and positive rescaling; if its positive part is zero, the same vector is retained. It is then a leading vector of the clipped operator. This convention handles the zero estimate without introducing a different statistical rule.

The term signal energy below means the expected total squared norm of the centered latent curves. The normalization $\tr A_j=1$ fixes this expected total variance per array at $\tr C$. Hence comparisons across $q_j$ hold total energy fixed. Maintaining a fixed signal level in every newly added channel is a different experiment; Section~\ref{sec:v2-discussion} explains how known group amplitudes translate between them.

The fixed-gap variational principle gives, for the selected leading projector,
\begin{equation}\label{eq:projector}
 \norm{\hatP-P_1(C)}_{\HS}^2
 \leq\min\{2,4\delta^{-2}\norm{\hatC-C}_{\HS}^2\}.
\end{equation}
Indeed, writing $P=P_1(C)$ and $\Delta=\hatC-C$,
$\delta\norm{P-\hatP}_{\HS}^2/2\leq
\ip{\Delta}{\hatP-P}_{\HS}\leq\norm\Delta_{\HS}\norm{\hatP-P}_{\HS}$.
The trace notation $R=\tr C$ in the Gaussian coefficient calculations is
separate from the lowercase Haar cutoff $r$ in the fresh-grid construction.
The deterministic-grid proxies are denoted $a_j^{\rm reg},B_m^{\rm reg}$,
and the fresh square proxies $a_j^{\rm pair},B_m^{\rm pair}$.

\section{Exact risk and heterogeneous pooling}
\label{v2:sec:upper}

In the finite-basis experiment, each independent array is a
$q_j\times d$ Gaussian matrix $Y_i^j$ with
\[
\Cov(\operatorname{vec}Y_i^j)=A_j\otimes C+\nu_jI_{q_jd},
\qquad \tr A_j=1,\quad A_j\succeq0,\quad C\succeq0.
\]
The common covariance matrix represents an operator in a known orthonormal
functional basis; Frobenius and operator Hilbert--Schmidt losses coincide.
Write
\[
R=\tr C,\qquad Q=\norm C_F^2,\qquad b_j=\tr(A_j^2),\qquad
T_i^j=(Y_i^j)^\top Y_i^j-q_j\nu_jI_d,\qquad
\overline T_j=\frac1{n_j}\sum_{i=1}^{n_j}T_i^j.
\]
The noise levels $\nu_j$ are known. With an exactly grid-orthonormal
functional basis on a group's grid of size $p_j$ and pointwise noise
variance $\sigma_j^2$, they equal $\nu_j=\sigma_j^2/p_j$.

\begin{proposition}[Exact scalar-weight oracle]
\label{v2:prop:oracle}
For deterministic weights with $\sum_jw_j=1$, the estimator
$\widetilde C_w=\sum_jw_j\overline T_j$ satisfies
\begin{align}
\E\norm{\widetilde C_w-C}_F^2
&=\sum_j\frac{w_j^2v_j}{n_j},\label{v2:eq:weighted-risk}\\
v_j&=b_j(R^2+Q)+2\nu_j(d+1)R
+q_j\nu_j^2(d^2+d).\label{v2:eq:array-variance}
\end{align}
If every $v_j>0$, the unique minimizing weights, even among signed
weights, and the minimum variance are
\begin{equation}
w_j^*=\frac{n_j/v_j}{\sum_\ell n_\ell/v_\ell},
\qquad
\mathcal V_*(n)=\left(\sum_jn_j/v_j\right)^{-1}.
\label{v2:eq:oracle-weights}
\end{equation}
If a group has $v_j=0$, putting all weight on its deterministic mean
gives zero variance, and $\mathcal V_*(n)$ is interpreted as zero.
\end{proposition}

In the noiseless experiment, $v_j=(R^2+Q)b_j$ and the oracle count is
\begin{equation}
M_b=\sum_jn_j/b_j,\qquad
\mathcal V_*(n)=\frac{R^2+Q}{M_b}.
\label{v2:eq:oracle-effective-count}
\end{equation}
This differs from $N^2/\sum_jn_jb_j$, the effective count of sample-size
weights, where $N=\sum_jn_j$. Cauchy--Schwarz shows that $M_b$ is no
smaller. With two equally sized groups and $(b_1,b_2)=(1,1/q)$,
sample-size weighting has count asymptotic to $4n$, whereas the oracle
count is asymptotic to $nq$.

To keep losses bounded without sacrificing an upper bound, define
\begin{equation}
\Pi_V(M)=
\begin{cases}
M_+\min\{1,V/\norm{M_+}_F\},&M_+\ne0,\\
0,&M_+=0.
\end{cases}
\label{v2:eq:bounded-projection}
\end{equation}
For every positive semidefinite $C$ with $\tr C\leq V$,
$\norm{\Pi_V(M)-C}_F\leq\norm{M-C}_F$ and
$\norm{\Pi_V(M)-C}_F^2\leq2V^2$.

\begin{theorem}[Noise-aware upper bound over unknown-channel classes]
\label{v2:thm:finite-upper}
Assume $\tr C\leq V$ and
\[
1\leq k_j\leq q_j,\qquad b_j\leq k_j^{-1}.
\]
The integers $k_j$ are known class bounds; the matrices $A_j$ are
unknown. Set
\begin{equation}
g_j=k_j^{-1}+\nu_j+q_j\nu_j^2,\qquad
H=\sum_j\frac{n_j}{g_j},\qquad
a(d,V)=\max\{2V^2,2(d+1)V,d(d+1)\}.
\label{v2:eq:noise-information}
\end{equation}
With $w_j=(n_j/g_j)/H$ and $\widehat C=\Pi_V(\widetilde C_w)$,
\begin{equation}
\E\norm{\widehat C-C}_F^2
\leq\min\{2V^2,a(d,V)/H\}.
\label{v2:eq:finite-upper}
\end{equation}
If $C$ has leading eigengap at least $\delta>0$, choose its empirical
leading projector with a fixed measurable eigenvector selection before
truncation. Then
\begin{equation}
\E\norm{\widehat P-P_1(C)}_F^2
\leq\min\{2,4a(d,V)/(\delta^2H)\}.
\label{v2:eq:finite-projector}
\end{equation}
\end{theorem}

The matching lower bounds establish the rate
$\min\{1,H^{-1}\}$ for fixed $d,V$ and a fixed positive gap.
The dimensions $q_j$, bounds $k_j$, and noise levels may vary.
This statement does not assert a sharp dependence on a growing
functional basis dimension $d$. In particular, the term $q_j\nu_j^2$
is necessary over the stated broad channel class, which includes
isotropic full-rank factors as well as flat rank-$k_j$ factors; it
need not be necessary in every smaller known-channel class.

\section{Learning the pooling weights}
\label{v2:sec:adaptive}

The oracle in Proposition~\ref{v2:prop:oracle} depends on unknown
covariance quantities. The following construction learns its scalar
weights from independent pilot observations. Its moment constants do
not depend on $q_j$ or $d$.

\begin{lemma}[Paired pilot moment bound]
\label{v2:lem:pilot-moment}
For two independent single-array statistics $T,T'$ from group $j$, let
\[
Z=\frac12\norm{T-T'}_F^2.
\]
Then $\E Z=v_j$, $\E Z^2\leq9v_j^2$, and
$\Var Z\leq8v_j^2$.
\end{lemma}

Fix $0<\gamma<1$ and $0<\eta<1$. Choose
\begin{equation}
\ell=\lceil32/\gamma^2\rceil,\qquad
K\ \text{odd},\quad K\geq8\log(J/\eta),\qquad
h=2\ell K.
\label{v2:eq:pilot-design}
\end{equation}
Assume $n_j>h$. Reserve the first $h$ arrays of each group as a pilot,
split them into $K$ blocks of $\ell$ disjoint pairs, average $Z$ within
each block, and let $\widehat v_j$ be the median of the $K$ block means.
The remaining $m_j=n_j-h$ arrays give independent validation means
$\overline T_j^{\,\mathrm{val}}$. If all variance estimates are positive,
set
\begin{equation}
\widehat w_j=
\frac{m_j/\widehat v_j}{\sum_\ell m_\ell/\widehat v_\ell},
\qquad
\widehat C_{\rm ad}
=\Pi_V\left(\sum_j\widehat w_j
\overline T_j^{\,\mathrm{val}}\right).
\label{v2:eq:adaptive-weights}
\end{equation}
If any $\widehat v_j=0$, allocate weight only among the zero-estimate
groups. This convention covers deterministic zero-variance cases.

\begin{theorem}[Adaptive scalar-oracle inequality]
\label{v2:thm:adaptive}
The pilot event
\[
\mathcal E=\{\ |\widehat v_j-v_j|\leq\gamma v_j
\text{ for every }j\ \}
\]
has probability at least $1-Je^{-K/8}\geq1-\eta$. On this event the
conditional mean risk, given the entire pilot, is at most
\begin{equation}
\E\!\left[\norm{\widehat C_{\rm ad}-C}_F^2
\,\middle|\,\text{pilot}\right]
\leq\frac{\mathcal V_*(m)}{1-\gamma^2}.
\label{v2:eq:adaptive-conditional}
\end{equation}
Unconditionally,
\begin{equation}
\E\norm{\widehat C_{\rm ad}-C}_F^2
\leq\frac{\mathcal V_*(m)}{1-\gamma^2}+2V^2\eta.
\label{v2:eq:adaptive-risk}
\end{equation}
For a finite reconstruction with population covariance $C^\circ$,
the same assertion holds with
$\norm{C^\circ-C}_{\HS}^2$ added to the right sides and $v_j$
computed at $C^\circ$.
\end{theorem}

For $\gamma=1/2$, the block size is $\ell=128$ and the conditional
inflation is $4/3$. With $J=3$ and $K=47$, the pilot uses $12032$
arrays per group and has simultaneous failure probability at most
$3e^{-47/8}<0.01$. If $n_j\geq2h$ for every group, then
$\mathcal V_*(m)\leq2\mathcal V_*(n)$, giving factor $8/3$ relative to
the oracle using the entire observation budget. The independence
requirement is substantive: including pilot arrays in the same weighted
validation means is not justified by this proof.

In the noiseless case the adaptive rule uses neither $k_j$ nor $b_j$ and
has variance bounded by
\[
\frac{R^2+Q}{(1-\gamma^2)\sum_jm_j/b_j}.
\]
It therefore attains, up to constants and the pilot failure term, the
minimax rate simultaneously over all effective-rank classes
$b_j\leq1/k_j$ for which the pilot budget is available.

\begin{corollary}[Adaptation over unknown effective-channel bounds]
\label{v2:cor:adaptive-classes}
In the finite-basis experiment, set $M_{\max}=\sum_jn_jq_j>1$ and
choose $\eta=M_{\max}^{-1}$ in the pilot design, with fixed
$0<\gamma<1$. If $n_j\geq2h$ for every group, the same procedure,
which does not use the class bounds $k_j$, obeys for every such class
\begin{equation}
\sup\E\norm{\widehat C_{\rm ad}-C}_F^2
\leq\min\left\{2V^2,
\frac{2a(d,V)/(1-\gamma^2)+2V^2}{H}\right\}.
\label{v2:eq:adaptive-classes}
\end{equation}
Thus, at fixed $d,V$ and fixed positive gap, it attains the covariance
and leading-projector minimax orders simultaneously over these classes.
This assertion requires the stated pilot budget; the simulation choice
$\eta=0.01$ illustrates the conditional oracle theorem and is not
silently substituted for $\eta=M_{\max}^{-1}$ here.
\end{corollary}

\begin{corollary}[An asymptotically lossless pilot]
\label{v2:cor:near-oracle}
Let $M_{\max}=\sum_jn_jq_j$, $n_{\min}=\min_jn_j$, and suppose
$n_{\min}\to\infty$, $R\geq\rho>0$ with fixed $V,\rho$, and
$\log(JM_{\max}^2)/n_{\min}\to0$.
Choose $\eta=M_{\max}^{-2}$ and $\gamma\to0$ slowly enough that
$\gamma^{-2}\log(J/\eta)/n_{\min}\to0$, taking $K$ to be the
smallest admissible odd integer in~\eqref{v2:eq:pilot-design}. Then
\begin{equation}
\E\norm{\widehat C_{\rm ad}-C}_F^2
\leq(1+o(1))\mathcal V_*(n).
\label{v2:eq:near-oracle}
\end{equation}
For a reconstructed functional target, assume
$R=\tr C^\circ\geq\rho$ and add its squared deterministic
reconstruction bias.
\end{corollary}

\section{Functional smoothing and a dense-grid regime}
\label{v2:sec:smoothing}

Return to $\mathcal H_D=L^2([0,1];\mathbb R^D)$ and a centered Gaussian
process $Z$ with covariance $C$, satisfying
\[
\sup_t\E\norm{Z(t)}^2\leq V,\qquad
\E\norm{Z(t)-Z(u)}^2\leq L|t-u|^{2\alpha},
\qquad 0<\alpha\leq1.
\]
All arrays have latent covariance $A_j\otimes C$ and independent
pointwise noise of variance $\sigma_j^2$.
For any $1\leq m\leq p$, partition the $p$ elementary grid cells into
$m$ contiguous blocks with counts
$\ell_b\in\{\lfloor p/m\rfloor,\lceil p/m\rceil\}$.
The corresponding interval has width $h_b=\ell_b/p$ and normalized
indicator $\phi_b=h_b^{-1/2}\mathbf1_{I_b}$. Its observed coefficient is
\begin{equation}
y_{b,a,d}^j=
\frac1{\sqrt{p\ell_b}}\sum_{u:\,t_u\in I_b}Y_{a,d}^j(t_u).
\label{v2:eq:balanced-coefficients}
\end{equation}
Thus the coefficient noise variance is exactly $\nu_j=\sigma_j^2/p$
in every bin, including when $m$ does not divide $p$.
Let $C_{m,p}$ be the covariance of the latent function equal to the
arithmetic mean of the grid values in each block. Its coefficient
dimension is $r=Dm$. Put
\begin{equation}
h_{\max}=\frac{\lceil p/m\rceil}{p},\qquad
B_m^{\rm reg}=\frac{4VL}{2\alpha+1}h_{\max}^{2\alpha}.
\label{v2:eq:bin-bias}
\end{equation}

\begin{theorem}[A dimension-explicit functional upper bound]
\label{v2:thm:binned}
For the balanced-bin reconstruction,
$\tr C_{m,p}\leq V$ and
$\norm{C_{m,p}-C}_{\HS}^2\leq B_m^{\rm reg}$.
The exact weighted risk is
\begin{equation}
\E\norm{\widetilde C_{w,m}-C}_{\HS}^2
=\norm{C_{m,p}-C}_{\HS}^2+\sum_jw_j^2v_j(m)/n_j,
\label{v2:eq:binned-exact}
\end{equation}
where
\[
v_j(m)=b_j(R_m^2+Q_m)+2\nu_j(Dm+1)R_m
+q_j\nu_j^2\{(Dm)^2+Dm\},
\]
$R_m=\tr C_{m,p}$ and $Q_m=\norm{C_{m,p}}_{\HS}^2$.
If $b_j\leq1/k_j$, define
\begin{equation}
a_j^{\rm reg}(m)=\frac{2V^2}{k_j}+2\nu_j(Dm+1)V
+q_j\nu_j^2\{(Dm)^2+Dm\}.
\label{v2:eq:bin-proxy}
\end{equation}
Weights proportional to $n_j/a_j^{\rm reg}(m)$, followed by $\Pi_V$, give
\begin{equation}
\E\norm{\widehat C_m-C}_{\HS}^2
\leq B_m^{\rm reg}+\left(\sum_jn_j/a_j^{\rm reg}(m)\right)^{-1}.
\label{v2:eq:binned-upper}
\end{equation}
\end{theorem}

One may minimize the explicit right side over $1\leq m\leq p$ when
$\alpha,L,V$ and the channel class bounds are supplied. Without a
matching lower construction this infimum is an upper bound, not a
general noisy-H\"older minimax theorem.

\begin{corollary}[Noiseless and dense-grid minimax upper rate]
\label{v2:cor:dense}
Let $M=\sum_jn_jk_j$. In the absence of noise, the full grid $m=p$ and
weights $w_j=n_jk_j/M$ give
\begin{equation}
\E\norm{\widehat C-C}_{\HS}^2
\leq\frac{4VL}{2\alpha+1}p^{-2\alpha}+\frac{2V^2}{M}.
\label{v2:eq:noiseless-upper}
\end{equation}
With noise, set
\[
m_0=\min\{p,\lceil M^{1/(2\alpha)}\rceil\}.
\]
Suppose, for a fixed $c\geq0$,
\begin{equation}
\max_j\frac{\sigma_j^2}{p}\,Dm_0\sqrt{q_jk_j}\leq c.
\label{v2:eq:dense-condition}
\end{equation}
Using the same weights on the $m_0$ balanced bins gives
\begin{equation}
\E\norm{\widehat C_{m_0}-C}_{\HS}^2
\leq\frac{4VL}{2\alpha+1}
\left(p^{-2\alpha}+\frac{2^{2\alpha}}M\right)
+\frac{2(V+c)^2}{M}.
\label{v2:eq:dense-upper}
\end{equation}
For a fixed leading eigengap, the projector risk has the same order.
The flat-rank lower subclasses give the matching order
$M^{-1}+p^{-2\alpha}$ under the stated richness conditions for the
functional class. Condition~\eqref{v2:eq:dense-condition} is sufficient;
it is not claimed necessary.
\end{corollary}

\paragraph{Joint pilot selection of weights and resolution}
For a finite set $\mathcal M$ of resolutions, the same pilot arrays may
be used to estimate every $v_j(m)$.
Choose $K\geq8\log(J|\mathcal M|/\eta)$ and retain the independent
validation arrays. Let
$\widehat{\mathcal V}_m=(\sum_jm_j/\widehat v_j(m))^{-1}$,
interpreted as zero if any $\widehat v_j(m)=0$,
and choose the resolution minimizing
\[
B_m^{\rm reg}+\frac{\widehat{\mathcal V}_m}
{(1-\gamma)(1-\gamma^2)}.
\]
The proof of Theorem~\ref{v2:thm:adaptive}, with a union bound, gives
\begin{equation}
\E\norm{\widehat C_{\widehat m}-C}_{\HS}^2
\leq\inf_{m\in\mathcal M}
\left\{B_m^{\rm reg}+\frac{\mathcal V_*(m_1,\ldots,m_J;m)}
{(1-\gamma)^2}\right\}+2V^2\eta.
\label{v2:eq:adaptive-resolution}
\end{equation}
Here $\mathcal V_*(m_1,\ldots,m_J;m)$ is the variance oracle at
resolution $m$ with validation counts $m_j$.
The selection adapts to unknown covariance geometry, not to unknown
$\alpha,L,V$.

\begin{corollary}[Functional adaptation over unknown channel classes]
\label{v2:cor:adaptive-dense}
Let $M_{\max}=\sum_jn_jq_j>1$, take $\mathcal M=\{1,\ldots,p\}$
and $\eta=M_{\max}^{-1}$, and fix $0<\gamma<1$.
Use $\ell=\lceil32/\gamma^2\rceil$, the smallest odd integer
$K\geq8\log(JpM_{\max})$, and $h=2\ell K$.
Assume $n_j\geq2h$ for every group.
Supply $\alpha,L,V$ to the resolution criterion, but do not supply
the class bounds $k_j$ or their sum $M=\sum_jn_jk_j$.
For every channel class satisfying the dense-grid condition
\eqref{v2:eq:dense-condition}, the selected estimate obeys
\begin{equation}
\E\norm{\widehat C_{\widehat m}-C}_{\HS}^2
\leq \frac{4VL}{2\alpha+1}
\left(p^{-2\alpha}+\frac{2^{2\alpha}}M\right)
+\frac{4(V+c)^2/(1-\gamma)^2+2V^2}{M}.
\label{v2:eq:adaptive-dense}
\end{equation}
The bound also holds in the noiseless experiment with $c=0$.
For fixed class constants and a fixed positive leading gap, this
gives simultaneous covariance and projector minimax orders
$M^{-1}+p^{-2\alpha}$ over these classes, subject to the pilot
budget. It does not assert adaptation to unknown smoothness.
\end{corollary}

\paragraph{What a known-channel oracle can do}
If $A_j$ is known, rotate its channels into its eigenbasis and discard
zero-eigenvalue rows. For each positive eigenvalue $\lambda_{j,a}$,
the unbiased row estimator
$(z_{j,i,a}z_{j,i,a}^\top-\nu_jI_d)/\lambda_{j,a}$
has variance
\begin{equation}
h_{j,a}=R^2+Q+\frac{2\nu_j(d+1)R}{\lambda_{j,a}}
+\frac{\nu_j^2(d^2+d)}{\lambda_{j,a}^2}.
\label{v2:eq:known-channel-variance}
\end{equation}
Its independent-row scalar oracle variance is
$(\sum_jn_j\sum_{a:\lambda_{j,a}>0}h_{j,a}^{-1})^{-1}$.
Without noise this is
$(R^2+Q)/\sum_jn_j\operatorname{rank}(A_j)$, which can be much smaller
than~\eqref{v2:eq:oracle-effective-count} for nonflat spectra.
The adaptive rule above learns scalar group variances; it does not
learn arbitrary channel eigenspaces or attain this stronger
known-channel benchmark.
\section{Lower bounds for known coefficients and regular grids}\label{sec:v2-lower-results}

\subsection{Effective-rank constraints and the noiseless functional rate}

\begin{theorem}[Noiseless effective-rank lower bounds]\label{thm:v2-noiseless-lower}
Consider the common-grid Gaussian functional experiment with no measurement
noise. Suppose the unknown channel matrices satisfy
\[
 A_j\succeq0,\qquad \tr A_j=1,\qquad
 \norm{A_j}_F^2\leq 1/k_j,
 \qquad 1\leq k_j\leq q_j,
\]
where the integers $k_j$ are known class bounds. Put $M=\sum_jn_jk_j$.
Let the common covariance satisfy
\eqref{eq:v2-variance}--\eqref{eq:v2-trace}, with
$0<\alpha\leq1$, $V\geq3$, $L\geq8\pi^2$,
$0<\tau_0\leq1$, and leading gap at least $0<\delta\leq1/2$.
Then, over this entire parameter class,
\begin{align}
 \inf_{\widehat C}\sup \E\norm{\widehat C-C}_{\HS}^2
 &\geq \frac3{8192}\bigl(M^{-1}+p^{-2\alpha}\bigr),
 \label{eq:v2-noiseless-cov-lower}\\
 \inf_{\widehat P}\sup \E\norm{\widehat P-P_1(C)}_{\HS}^2
 &\geq \frac3{2048}\bigl(M^{-1}+p^{-2\alpha}\bigr).
 \label{eq:v2-noiseless-proj-lower}
\end{align}
Both assertions remain true with $\tr C=1$.
The same lower bounds remain valid after adding independent
parameter-independent measurement noise: the noisy observations are a
less informative experiment. They need not be sharp in every noisy regime.
\end{theorem}

This theorem concerns a parameter class whose effective channel ranks are
at least the specified $k_j$. It does not by itself establish an
instance-dependent oracle theorem with the unknown actual ranks
$1/\norm{A_j}_F^2$ substituted into $M$.

\subsection{Noise and channel dimension in a known functional subspace}

\begin{theorem}[Known-basis covariance and projector lower bounds]
\label{thm:v2-finite-lower}
Consider the known-basis experiment with functional coefficient dimension
$d\geq2$, exact discrete orthonormality on the observation grid, and
coefficient-noise variance $\nu_j\geq0$ in group $j$.
The common coefficient covariance is positive semidefinite with
$\tau_0\leq\tr C\leq V$, where $0<\tau_0\leq1\leq V$.
The unknown $A_j$ obey the effective-rank constraints above.
Write
\[
 g_j=\frac1{k_j}+\nu_j+q_j\nu_j^2,
 \qquad H=\sum_j\frac{n_j}{g_j}.
\]
For any $0<\delta\leq1/2$, restrict the covariance class further to
$\lambda_1(C)-\lambda_2(C)\geq\delta$. Then
\begin{align}
 \inf_{\widehat C}\sup \E\norm{\widehat C-C}_{\HS}^2
 &\geq \frac3{4096}\min\{1,H^{-1}\},
 \label{eq:v2-finite-cov-lower}\\
 \inf_{\widehat P}\sup \E\norm{\widehat P-P_1(C)}_{\HS}^2
 &\geq \frac3{1024}\min\{1,H^{-1}\}.
 \label{eq:v2-finite-proj-lower}
\end{align}
These lower bounds hold even with $\tr C=1$. They match the
known-basis upper order with constants depending on $d,V$ and, for the
projector upper bound, the fixed gap.
\end{theorem}

\begin{corollary}[Revealing the channel factors]
\label{cor:v2-revealed-channels}
Under the assumptions of Theorem~\ref{thm:v2-finite-lower}, suppose the
statistician additionally observes the exact matrices $A_1,\ldots,A_J$.
The lower bounds~\eqref{eq:v2-finite-cov-lower} and
\eqref{eq:v2-finite-proj-lower} remain valid when the infima range over
estimators using this additional information. Together with
Theorem~\ref{v2:thm:finite-upper}, they imply the same uniform minimax order
$\min\{1,H^{-1}\}$ in the revealed- and unknown-channel experiments,
with $d,V,\delta$ controlled.
\end{corollary}

This equality of worst-case orders does not assert equality of
pointwise efficiency, of exact minimax constants, or of optimal
estimators at a given channel spectrum. Revealing nonflat channel
matrices can substantially improve pointwise estimation.

There is no discretization term in this known-subspace experiment:
the model confines the signal to a known span that is recovered exactly
from the grid. A fixed-grid ambiguity term belongs to the larger
functional class, as follows.

\begin{corollary}[A general noisy functional lower bound]
\label{cor:v2-functional-noisy-lower}
In the functional class of Theorem~\ref{thm:v2-noiseless-lower}, now allow
known group-specific measurement variances $\sigma_j^2\geq0$ and let
$p\geq3$. Put $\nu_j=\sigma_j^2/p$ and use the same $g_j,H$ as in
Theorem~\ref{thm:v2-finite-lower}. Then
\begin{align}
 \inf_{\widehat C}\sup \E\norm{\widehat C-C}_{\HS}^2
 &\geq \frac3{8192}
 \left\{\min(1,H^{-1})+p^{-2\alpha}\right\},
 \label{eq:v2-functional-noisy-cov-lower}\\
 \inf_{\widehat P}\sup \E\norm{\widehat P-P_1(C)}_{\HS}^2
 &\geq \frac3{2048}
 \left\{\min(1,H^{-1})+p^{-2\alpha}\right\}.
 \label{eq:v2-functional-noisy-proj-lower}
\end{align}
Both statements hold in the fixed-trace subclass.
\end{corollary}

This corollary is a lower bound, not a claim that the full H\"older-class
minimax risk equals its right-hand side in every noisy regime. A matching
upper bound outside the separately stated dense-grid regime requires
additional analysis of functional complexity.

\begin{remark}[A counterexample at fixed total signal energy]
\label{ex:v2-noisy-counterexample}
Take one group, one functional component, $n=p$, $q=k=p^3$,
$\sigma^2=1$, and the known isotropic matrix $A=I_q/q$.
Then the actual effective channel rank is $q$, but
\[
 \nu=p^{-1},\qquad
 g=p^{-3}+p^{-1}+p,\qquad
 H=\frac{p}{p+p^{-1}+p^{-3}}<1.
\]
The covariance and leading-projector minimax risks remain bounded below
by positive constants, even for the trace-one two-dimensional rotation
family in the proof. In contrast,
$(nq)^{-1}+p^{-2\alpha}=p^{-4}+p^{-2\alpha}\to0$.
Thus that formula is false uniformly with fixed positive measurement
noise and growing channel dimension, even if $A$ is known.
The normalization $\tr A=1$ keeps total latent array energy fixed as
$q$ changes; per-channel signal variance decreases. These are not nested
experiments obtained by adding channels at a fixed per-channel signal
level. For comparison, with unnormalized $A=I_q$, dividing observations
by $\sqrt q$ gives normalized $A=I_q/q$ and coefficient noise $\nu/q$.
For $k=q$, the resulting index is
$g=(1+\nu+\nu^2)/q$, so the usual channel gain persists at a fixed
per-channel signal scale.
\end{remark}

\subsection{A sharp scalar-energy experiment with unknown channel factors}

\begin{proposition}[Scalar energy and nuisance-spectrum perturbations]
\label{prop:v2-energy}
Suppose the common functional covariance is
$C_\tau=\tau e_0\otimes e_0$, with $e_0(t)=1$ in the first component and
$\tau\in[a,b]$, where $0<a<b<\infty$.
The unknown channel matrices satisfy
$\tr A_j=1$ and $\norm{A_j}_F^2\leq1/k_j$.
Let $\nu_j=\sigma_j^2/p$ and define
\[
 r_j(t)=\frac{t^2}{k_j}+2t\nu_j+q_j\nu_j^2,
 \qquad H_b=\sum_j\frac{n_j}{r_j(b)}.
\]
The scalar minimax risk $\mathcal R_{\rm en}$ obeys
\begin{equation}
 \frac3{512}\min\{(b-a)^2,H_b^{-1}\}
 \leq \mathcal R_{\rm en}
 \leq \min\left\{\frac{(b-a)^2}{4},\frac2{H_b}\right\}.
 \label{eq:v2-energy-minimax}
\end{equation}
The upper estimator uses only the known class endpoint $b$, the
effective-rank bounds, dimensions and noise levels; the individual
$A_j$ remain unknown.
\end{proposition}
\section{Unknown bounded group amplitudes in the finite-basis experiment}
\label{v2:sec:amplitudes}

The normalization $\tr A_j=1$ in the preceding model fixes equal total
latent energy across groups. In a known functional basis, this restriction
can be relaxed while retaining the same minimax order. Consider
\begin{equation}
\begin{gathered}
\Cov(\operatorname{vec}Y_i^j)=s_jA_j\otimes F+\nu_jI_{q_jd},
\qquad F\succeq0,\quad\tr F=1,\\
A_j\in\mathcal A(q_j,k_j),\qquad
0<s_{\min}\leq s_j\leq s_{\max}<\infty.
\end{gathered}
\label{v2:eq:amplitude-model}
\end{equation}
The common parameter $F$ is now a normalized functional covariance shape;
$s_j$ is the group's total latent energy. The individual amplitudes are
unknown. The known class lower bound $s_{\min}$ will stabilize a scalar
normalization. This section concerns only the known finite functional span.

Use $g_j,H$ from~\eqref{v2:eq:noise-information} and the positive deterministic
weights $w_j=(n_j/g_j)/H$. With the same noise-corrected partial traces
$\overline T_j$, define
\begin{equation}
G=\sum_jw_j\overline T_j,\qquad
T_w=\tr G,\qquad
\widehat s_w=\max\{T_w,s_{\min}/2\},\qquad
\widehat F=\Pi_1(G/\widehat s_w).
\label{v2:eq:amplitude-estimator}
\end{equation}
Here $\Pi_1$ is~\eqref{v2:eq:bounded-projection} with radius one.
The estimate is positive semidefinite with Hilbert--Schmidt norm at most
one, although its trace need not equal one.

\begin{theorem}[Unknown amplitudes: matching finite-basis rates]
\label{v2:thm:amplitudes}
Let $d\geq2$, and write
\begin{align}
a_s&=\max\{2s_{\max}^2,\,2(d+1)s_{\max},\,d(d+1)\},
\label{v2:eq:amplitude-as}\\
a_s'&=\max\{4s_{\max}^2,\,2(d+3)s_{\max},\,d^2+3d\}.
\label{v2:eq:amplitude-as-prime}
\end{align}
In model~\eqref{v2:eq:amplitude-model}, estimator
\eqref{v2:eq:amplitude-estimator} satisfies
\begin{equation}
\E\norm{\widehat F-F}_F^2
\leq\min\left\{2,\frac{8a_s'}{s_{\min}^2H}\right\}.
\label{v2:eq:amplitude-shape-upper}
\end{equation}
If $F$ has a leading eigengap at least $\delta>0$, its selected empirical
leading projector obeys
\begin{equation}
\E\norm{\widehat P-P_1(F)}_F^2
\leq\min\left\{2,\frac{4a_s}{s_{\min}^2\delta^2H}\right\}.
\label{v2:eq:amplitude-projector-upper}
\end{equation}

For $0<\delta\leq1/2$, the corresponding minimax risks, even when the
parameter class is restricted to that leading gap, satisfy
\begin{align}
\inf_{\widetilde F}\sup\E\norm{\widetilde F-F}_F^2
&\geq\frac{3c_s}{4096}\min\{1,H^{-1}\},
\label{v2:eq:amplitude-shape-lower}\\
\inf_{\widetilde P}\sup\E\norm{\widetilde P-P_1(F)}_F^2
&\geq\frac{3c_s}{1024}\min\{1,H^{-1}\},
\qquad c_s=\min\{1,s_{\min}^{-2}\}.
\label{v2:eq:amplitude-projector-lower}
\end{align}
Thus the common shape and its leading projector retain rate
$\min\{1,H^{-1}\}$ for fixed $d,s_{\min},s_{\max}$ and a fixed positive gap.
\end{theorem}

The shape normalization changes the statistical target. In particular,
the scalar inverse-variance optimality in
Proposition~\ref{v2:prop:oracle} does not automatically transfer to this
ratio estimator: both its numerator variance and its mean scale depend
on the weights. The theorem supplies a feasible minimax-rate estimator
with known class bounds; it does not assert an exact learned-weight
oracle result for unequal unknown amplitudes, or a full noisy
nonparametric extension.
\section{Proofs of the pooling and smoothing bounds}
\label{v2:app:upper}

\subsection{Gaussian fourth moments and the scalar-weight oracle}

For a centered Gaussian $q\times d$ matrix $Y$ with covariance
$A\otimes C+\nu I$ in row-major order,
\[
\Cov(Y_{a\ell},Y_{bh})=A_{ab}C_{\ell h}
+\nu\mathbf1_{\{a=b,\ell=h\}}.
\]
Let $T=Y^\top Y$. The Gaussian fourth-moment formula
\citep{Isserlis1918} gives
\begin{align*}
\Cov(Y_{a\ell}Y_{ah},Y_{b\ell}Y_{bh})
={}&\Cov(Y_{a\ell},Y_{b\ell})\Cov(Y_{ah},Y_{bh})\\
&+\Cov(Y_{a\ell},Y_{bh})\Cov(Y_{ah},Y_{b\ell}).
\end{align*}
Summing the first term over $a,b,\ell,h$ yields
$\norm A_F^2(\tr C)^2+2\nu d\,\tr A\,\tr C+q\nu^2d^2$.
The second yields
$\norm A_F^2\norm C_F^2+2\nu\,\tr A\,\tr C+q\nu^2d$.
Since $\tr A=1$, this is~\eqref{v2:eq:array-variance}.
Subtracting $q\nu I_d$ changes the mean but not the variance.
Independence proves~\eqref{v2:eq:weighted-risk}. Cauchy--Schwarz gives
\[
1=\left(\sum_jw_j\right)^2
\leq\left(\sum_j\frac{w_j^2v_j}{n_j}\right)
\left(\sum_j\frac{n_j}{v_j}\right),
\]
with equality exactly when $w_j$ is proportional to $n_j/v_j$.
This proves Proposition~\ref{v2:prop:oracle}.

\subsection{Clipping, class weights and leading projectors}

Write a symmetric matrix as $M=M_+-M_-$, with
$M_\pm\succeq0$ and $M_+M_-=0$. For $C\succeq0$,
\[
\norm{M-C}_F^2
=\norm{M_+-C}_F^2+\norm{M_-}_F^2+2\tr(M_-C)
\geq\norm{M_+-C}_F^2.
\]
Radial projection onto the Frobenius ball of radius $V$ is also
contractive toward every $C$ in that ball. Since
$\norm C_F\leq\tr C\leq V$, their composition is
$\Pi_V$ and cannot increase loss. Moreover
$\tr\{\Pi_V(M)C\}\geq0$, giving
$\norm{\Pi_V(M)-C}_F^2\leq2V^2$.
The same reasoning applies to finite-rank operators embedded in the
full functional Hilbert space.

Under the channel class, $b_j\leq1/k_j$, $R\leq V$ and
$Q\leq R^2\leq V^2$. Therefore
\[
v_j\leq\frac{2V^2}{k_j}+2\nu_j(d+1)V+q_j\nu_j^2d(d+1)
\leq a(d,V)g_j.
\]
With $w_j=(n_j/g_j)/H$, the exact weighted variance is at most
$a(d,V)\sum_jn_j/(g_jH^2)=a(d,V)/H$.
Clipping proves~\eqref{v2:eq:finite-upper}.

Let $P=P_1(C)$ and let $\widehat P$ be a leading projector of
$\widehat C$. The fixed-gap inequality and the variational principle
give
\[
\frac{\delta}{2}\norm{P-\widehat P}_F^2
\leq\langle C,P-\widehat P\rangle_F
\leq\langle C-\widehat C,P-\widehat P\rangle_F.
\]
Thus $\norm{P-\widehat P}_F^2\leq
4\delta^{-2}\norm{C-\widehat C}_F^2$.
The squared distance between rank-one projectors is at most two.
This proves~\eqref{v2:eq:finite-projector}.
Selecting the leading eigenvector of the raw matrix before positive
truncation remains valid if the positive part is zero.

\subsection{The paired pilot moment bound}

For independent copies $Y,Y'$, put
$G=(Y+Y')/\sqrt2$ and $H=(Y-Y')/\sqrt2$.
The Gaussian matrices $G,H$ are independent and have the same
covariance as $Y$. Deterministic noise corrections cancel, and
\[
Y^\top Y-(Y')^\top Y'=G^\top H+H^\top G.
\]
Consequently every coordinate of
$D=(T-T')/\sqrt2$ is a bilinear form $X=g^\top Mh$ in two independent
standard Gaussian vectors. A singular covariance is handled by its
square root on its support. Conditioning first on $g$ gives
\[
\E X^4=3\E(g^\top MM^\top g)^2
=3\left\{[\tr(MM^\top)]^2
+2\tr[(MM^\top)^2]\right\}
\leq9(\E X^2)^2.
\]
In an orthonormal coordinate representation,
\[
\E\norm D^4
=\sum_{a,b}\E(D_a^2D_b^2)
\leq\sum_{a,b}(\E D_a^4\,\E D_b^4)^{1/2}
\leq9\left(\sum_a\E D_a^2\right)^2.
\]
Since independent centering gives $\E\norm D^2=v_j$,
Lemma~\ref{v2:lem:pilot-moment} follows.
This proof supplies the factor nine explicitly; no
dimension-dependent hypercontractivity constant is hidden.

\subsection{Pilot concentration and inverse-variance stability}

A block average of $\ell$ independent values $Z$ has variance at most
$8v_j^2/\ell$. Chebyshev's inequality gives
\[
\Pr\{|\overline Z-v_j|>\gamma v_j\}
\leq\frac8{\ell\gamma^2}\leq\frac14.
\]
If a median of $K$ independent block means fails this bound, at least
$K/2$ blocks fail. Write $I_b$ for the independent block-failure
indicators. Since $\E3^{I_b}\leq3/2$, Markov's inequality gives
\[
\Pr\left\{\sum_{b=1}^KI_b\geq K/2\right\}
\leq 3^{-K/2}(3/2)^K
=(\sqrt3/2)^K\leq e^{-K/8}.
\]
The last step follows from $\log(4/3)\geq1/4$.
Union over the groups gives $\Pr(\mathcal E^c)\leq Je^{-K/8}$.

For completeness, the deterministic weighting inequality can be proved
directly. Suppose
$(1-\gamma)v_j\leq\widehat v_j\leq(1+\gamma)v_j$ for all $j$ and
all $v_j>0$. Put
\[
S=\sum_jm_j/v_j,\qquad
\pi_j=(m_j/v_j)/S,\qquad x_j=v_j/\widehat v_j.
\]
Then
\begin{equation}
\frac{\sum_j\widehat w_j^2v_j/m_j}{S^{-1}}
=\frac{\sum_j\pi_jx_j^2}{(\sum_j\pi_jx_j)^2}.
\label{v2:eq:kantorovich-ratio}
\end{equation}
Each $x_j$ lies in $[a,b]$, where
$a=(1+\gamma)^{-1}$ and $b=(1-\gamma)^{-1}$.
The inequality $(x-a)(b-x)\geq0$ gives
$\sum_j\pi_jx_j^2\leq(a+b)\mu-ab$,
where $\mu=\sum_j\pi_jx_j$. Maximizing
$[(a+b)\mu-ab]/\mu^2$ over $\mu\in[a,b]$ gives
\[
\frac{(a+b)^2}{4ab}=\frac1{1-\gamma^2}.
\]
This proves the claimed stability factor.

Conditional on the entire pilot, the validation means are independent
and unbiased and their weights are fixed. Their conditional raw risk
is therefore $\sum_j\widehat w_j^2v_j/m_j$.
Clipping cannot increase it. Integrating over $\mathcal E$, and using
the bound $2V^2$ on $\mathcal E^c$, proves
Theorem~\ref{v2:thm:adaptive}. If some $v_j=0$, the good pilot event
selects a deterministic zero-variance group, giving zero variance.
For a reconstructed covariance $C^\circ$, the conditional centered
stochastic error has zero expected inner product with $C^\circ-C$,
so its squared bias adds exactly.

For Corollary~\ref{v2:cor:adaptive-classes}, the class bound
$v_j\leq a(d,V)g_j$ and $m_j\geq n_j/2$ imply
$\mathcal V_*(m)\leq2a(d,V)/H$.
Moreover $g_j\geq1/k_j\geq1/q_j$, so $H\leq M_{\max}$ and
$2V^2\eta=2V^2/M_{\max}\leq2V^2/H$.
Combine these observations with~\eqref{v2:eq:adaptive-risk}, the
bounded-loss cap and the projector inequality. No choice in the
procedure uses $k_j$.

For Corollary~\ref{v2:cor:near-oracle}, the stated pilot choice makes
$h/n_{\min}\to0$. Since
$m_j\geq(1-h/n_{\min})n_j$,
\[
\mathcal V_*(m)
\leq\frac{\mathcal V_*(n)}{1-h/n_{\min}}.
\]
Also $b_j\geq1/q_j$ and $R\geq\rho$ imply
$v_j\geq\rho^2/q_j$, whence
$\mathcal V_*(n)\geq\rho^2/M_{\max}$.
The failure remainder $2V^2M_{\max}^{-2}$ is therefore
$o(\mathcal V_*(n))$.

\subsection{Balanced-bin covariance approximation}

Within a block $I_b$ containing $\ell_b$ grid cells, let
$\overline Z_b=\ell_b^{-1}\sum_{u:t_u\in I_b}Z(t_u)$.
The coefficient $\sqrt{h_b}\,\overline Z_b$ is associated with
$\phi_b=h_b^{-1/2}\mathbf1_{I_b}$.
Its noise variance is
$h_b\sigma_j^2/\ell_b=\sigma_j^2/p$, and disjoint blocks and components
have independent noise. Linear reconstruction preserves the tensor
factorization, so the Gaussian coefficient covariance is
$A_j\otimes C_{m,p}+\nu_jI_{q_jDm}$.

Jensen's inequality gives
$\E\norm{\overline Z_b}^2\leq V$ and thus
$\tr C_{m,p}\leq V$.
It also gives
\[
\E\norm{Z(t)-\overline Z_b}^2
\leq\frac{L}{\ell_b}\sum_{u:t_u\in I_b}|t-t_u|^{2\alpha}.
\]
For any $x\in I_b$, direct integration yields
\[
\int_{I_b}|t-x|^{2\alpha}\,dt
\leq\frac{h_b^{2\alpha+1}}{2\alpha+1}.
\]
Summing the integrated increment inequality gives
\[
\E\norm{Z_{m,p}-Z}_{\mathcal H_D}^2
\leq\frac{L}{2\alpha+1}\sum_bh_b^{2\alpha+1}
\leq\frac{Lh_{\max}^{2\alpha}}{2\alpha+1}.
\]
The rank-one tensor identity and Cauchy--Schwarz imply
\[
\norm{C_{m,p}-C}_{\HS}
\leq\left\{(\E\norm{Z_{m,p}}^2)^{1/2}
+(\E\norm Z^2)^{1/2}\right\}
(\E\norm{Z_{m,p}-Z}^2)^{1/2}.
\]
Both energy terms are at most $\sqrt V$, proving
\eqref{v2:eq:bin-bias}. The exact Gaussian identity at dimension $Dm$
and independence give~\eqref{v2:eq:binned-exact}.
Bounding $b_j$, $R_m$, and $Q_m$ gives
$v_j(m)\leq a_j^{\rm reg}(m)$; weights proportional to $n_j/a_j^{\rm reg}(m)$ yield
\eqref{v2:eq:binned-upper}.

\subsection{Noiseless and dense-grid consequences}

When $\nu_j=0$ and $w_j=n_jk_j/M$,
\[
\sum_j\frac{w_j^2b_j}{n_j}
\leq\frac1{M^2}\sum_jn_jk_j=\frac1M.
\]
Since $R_m^2+Q_m\leq2V^2$, choosing $m=p$ proves
\eqref{v2:eq:noiseless-upper}.

For the noisy statement, let $r_0=Dm_0$.
Since $q_j\geq k_j$ and $r_0\geq1$,
\eqref{v2:eq:dense-condition} implies
\begin{align*}
v_j(m_0)
&\leq\frac{2V^2}{k_j}
+4\nu_jr_0V+2q_j\nu_j^2r_0^2\\
&\leq\frac{2V^2+4Vc+2c^2}{k_j}
=\frac{2(V+c)^2}{k_j}.
\end{align*}
The same weights therefore have variance at most $2(V+c)^2/M$.
If $m_0=p$, then $h_{\max}=1/p$.
Otherwise $m_0\geq M^{1/(2\alpha)}$ and
$h_{\max}\leq2/m_0\leq2M^{-1/(2\alpha)}$.
In both cases
$h_{\max}^{2\alpha}\leq p^{-2\alpha}+2^{2\alpha}/M$,
which proves~\eqref{v2:eq:dense-upper}.
The projector assertion follows from the same deterministic spectral
inequality. Independent noise cannot increase the divergence in the
flat-rank lower experiments and cannot distinguish their identical
grid laws, so the corresponding functional lower bounds remain valid.

\subsection{Resolution selection and the known-channel comparison}

For a finite collection of binning resolutions, apply the pilot
concentration argument to all $J|\mathcal M|$ group--resolution
pairs. No independence across resolutions is required for the union
bound. On the simultaneous good event,
\[
(1-\gamma)\mathcal V_*(m_1,\ldots,m_J;m)
\leq\widehat{\mathcal V}_m
\leq(1+\gamma)\mathcal V_*(m_1,\ldots,m_J;m).
\]
The conditional risk at a selected resolution is bounded by its bias
bound plus $\mathcal V_*/(1-\gamma^2)$, hence by the selected criterion.
Comparing its minimum with every deterministic resolution gives
\eqref{v2:eq:adaptive-resolution}, because
$(1+\gamma)/[(1-\gamma)(1-\gamma^2)]=(1-\gamma)^{-2}$.
Clipping bounds the loss by $2V^2$ on the complement of the good event.

For Corollary~\ref{v2:cor:adaptive-dense}, the candidate $m_0$ from
Corollary~\ref{v2:cor:dense} belongs to $\mathcal M$.
Since $m_j\geq n_j/2$, the same class weights give validation
variance at most $4(V+c)^2/M$ there; the validation oracle can only
improve this bound. Substitute $m_0$ in~\eqref{v2:eq:adaptive-resolution},
use the bias bound from~\eqref{v2:eq:dense-upper}, and note that
$M\leq M_{\max}$ bounds the failure term by $2V^2/M$.
For zero noise the same proof takes $c=0$.
The fixed-gap spectral inequality gives the projector assertion.

Finally, when $A_j$ is known, its orthogonal eigenbasis makes the
Gaussian channel rows independent. A positive-eigenvalue row has
covariance $\lambda_{j,a}C+\nu_jI_d$.
For a Gaussian vector with covariance $\Sigma$,
$\E\norm{zz^\top-\Sigma}_F^2=(\tr\Sigma)^2+\tr(\Sigma^2)$.
Dividing by $\lambda_{j,a}^2$ and expanding proves
\eqref{v2:eq:known-channel-variance}. Applying the scalar-weight oracle
to all these independent rows proves the stated benchmark.
\section{Proofs of the dimension-dependent lower bounds}
\label{app:v2-lower}

\subsection{Two elementary testing facts}

We use the elementary estimation-to-testing reduction; see
\citet[Chapter~2]{Tsybakov2009} for the general framework.
For two Hilbert-space targets $T_0,T_1$ at squared distance $d_T^2$ and
data laws $Q_0,Q_1$, every estimator satisfies
\begin{equation}
 \max_{\ell=0,1}\E_\ell\norm{\widehat T-T_\ell}^2
 \geq\frac{d_T^2}{8}\{1-\TV(Q_0,Q_1)\}.
 \label{eq:v2-testing}
\end{equation}
To prove this, classify by the closer target. A testing error forces
estimation distance at least $d_T/2$. The sum of both testing errors is
at least $1-\TV$, and the larger risk is at least their average.
When $Q_0=Q_1$, the parallelogram identity instead gives $d_T^2/4$.
We use $\TV\leq\sqrt{\KL(Q_0\|Q_1)/2}$.

For positive $a,b$ and a planar rotation $R_\theta$, direct expansion of
the centered Gaussian divergence gives
\begin{equation}
 \KL\!\left\{N(0,\operatorname{diag}(a,b))
 \,\middle\|\,N(0,R_\theta\operatorname{diag}(a,b)R_\theta^\top)\right\}
 =\frac{(a-b)^2}{2ab}\sin^2\theta.
 \label{eq:v2-rotation-divergence}
\end{equation}
The determinant terms cancel and the remaining expression is one half
of $\tr(B_\theta^{-1}B_0)-2$. Common zero-variance coordinates can be
removed; adding parameter-independent observations does not alter the
divergence.

\subsection{Noiseless effective-rank lower bounds}

For each group fix
$A_j=P_j/k_j$, where $P_j$ projects onto its first $k_j$ coordinate
directions. These matrices have trace one and squared Frobenius norm
$1/k_j$, so they belong to the unknown-factor parameter class.
There are $k_j$ independent signal channels per array, each with
functional covariance $C/k_j$. Multiplying them by $\sqrt{k_j}$
reveals $M=\sum_jn_jk_j$ independent signal trajectories with covariance
$C$. For a lower bound we may reveal their latent coefficients as well.

Let $e_0(t)=1$, $e_1(t)=\sqrt2\sin(2\pi t)$, embedded in the first
functional component. Set
\[
 B_\theta=R_\theta
 \begin{pmatrix}3/4&0\\0&1/4\end{pmatrix}R_\theta^\top,
 \qquad
 C_\theta=\Cov(W_0e_0+W_1e_1),\quad W\sim N(0,B_\theta).
\]
These processes have trace one, leading gap $1/2$, pointwise total
variance at most three, and increment variance at most
$8\pi^2|t-s|^2\leq8\pi^2|t-s|^{2\alpha}$.
Take $\theta=1/(4\sqrt M)$.
The divergence of all latent coefficient vectors is at most
$(2/3)M\theta^2=1/24$ by~\eqref{eq:v2-rotation-divergence}.
The grid data are obtained by a parameter-independent map, so their
total variation distance is less than $1/4$.

The covariance and leading-projector squared separations are
$\tfrac12\sin^2\theta$ and $2\sin^2\theta$, respectively.
Using $\sin\theta\geq\theta/2$ and~\eqref{eq:v2-testing} gives
$3/(4096M)$ and $3/(1024M)$.

For the grid term, keep the same $A_j$ and set
\[
 h_p(t)=\tfrac14p^{-\alpha}\sin(2\pi pt),\qquad
 \beta_p=\norm{h_p}_{L^2}^2=\tfrac1{32}p^{-2\alpha},\qquad
 f_\pm=\frac{1\pm h_p}{\sqrt{1+\beta_p}},\qquad
 C_\pm=f_\pm\otimes f_\pm.
\]
The functions have unit norm because $\int h_p=0$.
Their covariances have trace one, leading gap one and pointwise variance
at most $25/16$. The inequality
\[
 |h_p(t)-h_p(s)|
 \leq\tfrac14p^{-\alpha}\min\{2,2\pi p|t-s|\}
 \leq\tfrac\pi2|t-s|^\alpha
\]
proves membership in the same regularity class.
At every sampled point $h/p$, both functions equal
$(1+\beta_p)^{-1/2}$, so the complete grid laws coincide. Meanwhile,
\[
 \norm{C_+-C_-}_{\HS}^2
 =\frac{8\beta_p}{(1+\beta_p)^2}\geq4\beta_p.
\]
The leading projectors equal these rank-one covariances.
The equal-law testing inequality gives $p^{-2\alpha}/32$ for both risks.
The maximum of the sampling and grid lower bounds is at least half
their sum, proving Theorem~\ref{thm:v2-noiseless-lower}.
Adding independent parameter-independent measurement noise is a Markov
transformation of the noiseless data. It cannot increase the divergence
of the sampling pair, and it preserves equality of the grid-pair laws.
Consequently the same lower bounds also apply to noisy observations.

\subsection{Known-basis lower bounds: the least informative endpoint rank}

In the known-basis experiment the coefficient array from group $j$ has
covariance $A_j\otimes C+\nu_j I_{q_jd}$.
For each group choose a rank $r_j\in\{k_j,q_j\}$, to be specified, and set
$A_j=P_{r_j}/r_j$ using the first $r_j$ channel directions.
Its squared Frobenius norm is $1/r_j\leq1/k_j$.
Use the common covariance $B_\theta$ above in the first two functional
coordinates and zeros in all remaining coordinates.

Each active channel has coefficient covariance
$B_\theta/r_j+\nu_j I_2$. Its two eigenvalues are
$3/(4r_j)+\nu_j$ and $1/(4r_j)+\nu_j$.
The other coordinates have parameter-independent noise distributions.
Consequently one array contributes the exact divergence
\begin{equation}
 I_j(r_j)\sin^2\theta,\qquad
 I_j(r)=\frac{r}{8(3/4+r\nu_j)(1/4+r\nu_j)}.
 \label{eq:v2-rank-information}
\end{equation}
This calculation also holds at $\nu_j=0$ after removing common zero
coordinates.

Write
\[
 D_j(r)=I_j(r)^{-1}
 =\frac{3}{2r}+8\nu_j+8r\nu_j^2.
\]
Choose $r_j$ to maximize $D_j(r)$ over $\{k_j,q_j\}$.
For $g_j=k_j^{-1}+\nu_j+q_j\nu_j^2$,
\begin{equation}
 \frac34g_j\leq
 \max\{D_j(k_j),D_j(q_j)\}
 \leq8g_j.
 \label{eq:v2-endpoint-comparison}
\end{equation}
For the lower inequality, the maximum is at least half the sum, which
is at least $3/(4k_j)+8\nu_j+4q_j\nu_j^2$.
For the upper inequality use $k_j\leq r\leq q_j$.
Thus $I_j(r_j)\leq4/(3g_j)$.

Set
\[
 H=\sum_j n_j/g_j,\qquad
 \theta=\tfrac14\min\{1,H^{-1/2}\}.
\]
Independence and~\eqref{eq:v2-rank-information} give
\[
 \KL(Q_0\|Q_\theta)
 =\sin^2\theta\sum_jn_jI_j(r_j)
 \leq\tfrac43\theta^2H\leq\tfrac1{12}.
\]
Hence $\TV\leq\sqrt{1/24}<1/4$.
The target distances satisfy
\[
 \norm{C_\theta-C_0}_{\HS}^2
 =\tfrac12\sin^2\theta
 \geq\frac1{128}\min\{1,H^{-1}\},
 \qquad
 \norm{P_1(C_\theta)-P_1(C_0)}_{\HS}^2
 \geq\frac1{32}\min\{1,H^{-1}\}.
\]
Applying~\eqref{eq:v2-testing} proves
Theorem~\ref{thm:v2-finite-lower}.
The lower alternatives have trace one and gap $1/2$, so all stated
trace and gap restrictions are respected.

\subsection{Revealed channel factors}

For Corollary~\ref{cor:v2-revealed-channels}, observe that each endpoint
rotation pair uses exactly the same matrices $A_j=P_{r_j}/r_j$ under
both covariance hypotheses. Revealing these matrices appends identical
deterministic information to the two data laws. Their divergence and
target separation are unchanged, so the preceding lower argument applies
to every estimator using the revealed matrices. Conversely, the
estimator in Theorem~\ref{v2:thm:finite-upper} ignores $A_j$ and is
available in the revealed-channel experiment as well. This gives
matching upper and lower orders for both experiments.

\subsection{Embedding the noisy lower bound in the functional class}

Use the first-component functions $e_0,e_1$ from the noiseless proof.
For every left grid with $p\geq3$,
\[
 \frac1p\sum_{h=0}^{p-1}
 \begin{pmatrix}e_0(t_h)\\e_1(t_h)\end{pmatrix}
 \begin{pmatrix}e_0(t_h)&e_1(t_h)\end{pmatrix}
 =I_2.
\]
Projecting grid observations onto these two sampled basis vectors gives
coefficient noise $\nu_j I_2$, with $\nu_j=\sigma_j^2/p$.
The orthogonal residual coordinates contain only Gaussian noise,
independent of these coefficients and of the parameter.
Thus the full grid experiment has exactly the divergence computed in
the preceding subsection. The two-dimensional alternatives satisfy
conditions~\eqref{eq:v2-variance}--\eqref{eq:v2-trace}, so the stochastic lower
bound applies to that larger class.

The grid-invisible pair from the noiseless proof still has exactly
identical observed laws after arbitrary independent measurement noise
is added. Choose $A_j=P_j/k_j$ for this second pair.
It gives the same $p^{-2\alpha}/32$ lower bound.
Taking half the sum proves
Corollary~\ref{cor:v2-functional-noisy-lower}.
This argument provides a lower bound only; it does not eliminate the
unknown functional complexity in a general noisy upper bound.

\subsection{Scalar energy: proof of Proposition~\ref{prop:v2-energy}}

Average the $p$ observations in time. For one array in group $j$ this
gives a vector $\bar Y_i^j$ with covariance
\[
 \Sigma_j=\tau A_j+\nu_j I_{q_j}.
\]
The remaining Gaussian time contrasts are parameter-independent and
independent of the average, so they contain no information about
$\tau,A_j$ in this constant-curve submodel.

For the upper bound define
\[
 U_j=\frac1{n_j}\sum_i\norm{\bar Y_i^j}_{\R^{q_j}}^2-q_j\nu_j.
\]
Then $\E U_j=\tau$ and
\[
 \Var(U_j)
 =\frac2{n_j}\{\tau^2\norm{A_j}_F^2+2\tau\nu_j+q_j\nu_j^2\}
 \leq\frac{2r_j(b)}{n_j}.
\]
Weights proportional to $n_j/r_j(b)$ give a weighted average of variance
at most $2/H_b$. Clipping it to $[a,b]$ cannot increase its risk.
Alternatively the constant midpoint has risk at most $(b-a)^2/4$.
Choose between these two estimators using their known upper bounds.

For the lower bound put $t_0=(a+b)/2$ and choose
$A_{j0}=P_{k_j}/k_j$.
Write
\[
 \Sigma_{j0}=t_0A_{j0}+\nu_j I_{q_j},
 \qquad s_j^{(2)}=\tr(\Sigma_{j0}^2)=r_j(t_0).
\]
For a common increment $\Delta>0$ define
\begin{align}
 \Sigma_{j1}
 &=\Sigma_{j0}+\frac{\Delta}{s_j^{(2)}}\Sigma_{j0}^2,
 \label{eq:v2-energy-cov-path}\\
 A_{j1}
 &=\frac{t_0A_{j0}
       +\Delta\,\Sigma_{j0}^2/s_j^{(2)}}{t_0+\Delta}.
 \label{eq:v2-energy-A-path}
\end{align}
These definitions ensure
$\Sigma_{j1}=(t_0+\Delta)A_{j1}+\nu_jI_{q_j}$.
They remain inside the effective-rank class. Indeed,
$\Sigma_{j0}^2/s_j^{(2)}$ is positive with trace one.
Its largest eigenvalue has multiplicity at least $k_j$, so it is at
most $1/k_j$. It and $A_{j0}$ therefore have operator norm at most
$1/k_j$, and~\eqref{eq:v2-energy-A-path} is their convex combination.
Consequently $\tr A_{j1}=1$ and
$\norm{A_{j1}}_F^2\leq\norm{A_{j1}}_{\rm op}\tr A_{j1}\leq1/k_j$.

The two covariance matrices commute. If $\lambda_\ell$ are the
positive eigenvalues of $\Sigma_{j0}$, their relative increments are
$u_\ell=\Delta\lambda_\ell/s_j^{(2)}\geq0$.
The elementary inequality
\[
 \log(1+u)-\frac{u}{1+u}\leq u^2/2,\qquad u\geq0,
\]
follows by integrating its derivative $u/(1+u)^2\leq u$.
The Gaussian divergence is therefore at most
\[
 \frac14\sum_\ell u_\ell^2
 =\frac{\Delta^2}{4s_j^{(2)}}.
\]
At zero noise, both distributions have the same support and the same
calculation applies on that support.

Since $t_0\geq b/2$, $r_j(t_0)\geq r_j(b)/4$, and hence
$\sum_jn_j/r_j(t_0)\leq4H_b$.
Take
\[
 \Delta=\frac14\min\{b-a,H_b^{-1/2}\}.
\]
Both $t_0$ and $t_0+\Delta$ lie in $[a,b]$, while the full divergence is
at most $\Delta^2H_b\leq1/16$.
Its total variation is less than $1/4$.
The target squared distance is
$\Delta^2=\frac1{16}\min\{(b-a)^2,H_b^{-1}\}$.
Equation~\eqref{eq:v2-testing} yields the lower constant $3/512$.
This proves~\eqref{eq:v2-energy-minimax}.
\section{Proof for unknown finite-basis group amplitudes}
\label{v2:app:amplitudes}

Put $Q=\norm F_F^2\leq1$, $b_j=\tr(A_j^2)$ and
$\overline s_w=\sum_jw_js_j\in[s_{\min},s_{\max}]$.
Then $\E G=\overline s_wF$ and $\E T_w=\overline s_w$.
The Gaussian fourth-moment calculation gives the single-array
Hilbert--Schmidt and trace variances
\begin{align}
v_j^{(s)}
&=s_j^2b_j(1+Q)+2\nu_js_j(d+1)
+q_j\nu_j^2d(d+1),\label{v2:eq:amplitude-array-var}\\
t_j^{(s)}
&=2\{s_j^2b_jQ+2\nu_js_j+q_jd\nu_j^2\}.
\label{v2:eq:amplitude-trace-var}
\end{align}
For the second identity, use
$\Var(\norm{\operatorname{vec}Y_i^j}^2)=
2\tr\{(s_jA_j\otimes F+\nu_jI)^2\}$.
Independence gives
\[
\E\norm{G-\overline s_wF}_F^2
=\sum_jw_j^2v_j^{(s)}/n_j,\qquad
\Var(T_w)=\sum_jw_j^2t_j^{(s)}/n_j.
\]
Since $Q\leq1$, $b_j\leq1/k_j$ and $s_j\leq s_{\max}$,
\[
v_j^{(s)}\leq a_sg_j,\qquad
v_j^{(s)}+t_j^{(s)}
\leq \frac{4s_{\max}^2}{k_j}
+2\nu_js_{\max}(d+3)+q_j\nu_j^2(d^2+3d)
\leq a_s'g_j.
\]
The selected weights consequently satisfy
\begin{equation}
\sum_jw_j^2v_j^{(s)}/n_j\leq a_s/H,\qquad
\sum_jw_j^2(v_j^{(s)}+t_j^{(s)})/n_j\leq a_s'/H.
\label{v2:eq:amplitude-pooled-var}
\end{equation}

Projection onto $[s_{\min}/2,\infty)$ contracts the distance to
$\overline s_w$, so
$|\widehat s_w-\overline s_w|\leq|T_w-\overline s_w|$.
From
\[
\frac G{\widehat s_w}-F
=\frac{G-\overline s_wF}{\widehat s_w}
+\frac{\overline s_w-\widehat s_w}{\widehat s_w}F,
\]
using $\widehat s_w\geq s_{\min}/2$ and $\norm F_F\leq1$, we obtain
\[
\E\norm{G/\widehat s_w-F}_F^2
\leq\frac8{s_{\min}^2}
\left\{\E\norm{G-\overline s_wF}_F^2+\Var(T_w)\right\}
\leq\frac{8a_s'}{s_{\min}^2H}.
\]
The projection $\Pi_1$ contracts distance to $F$ and caps squared loss
at two, proving~\eqref{v2:eq:amplitude-shape-upper}.

Positive scalar normalization and the subsequent radial clipping
preserve the chosen leading vector of $G_+$.
Compare $G_+$ with $\overline s_wF$, whose leading gap is at least
$\overline s_w\delta$. The spectral variational inequality and
positive-part contraction give
\[
\E\norm{\widehat P-P_1(F)}_F^2
\leq\frac4{\overline s_w^2\delta^2}
\E\norm{G-\overline s_wF}_F^2
\leq\frac{4a_s}{s_{\min}^2\delta^2H}.
\]
The cap two proves~\eqref{v2:eq:amplitude-projector-upper}.
No trace-normalization fluctuation is needed for this sharper
projector argument.

For the lower bounds, restrict the amplitude model to
$s_j=s_*=s_{\min}$ for every group. Dividing every observation by
$\sqrt{s_*}$ gives the fixed-trace submodels of
Theorem~\ref{thm:v2-finite-lower} with noise $\nu_j/s_*$.
Let
\[
g_j^*=k_j^{-1}+\nu_j/s_*+q_j\nu_j^2/s_*^2,\qquad
H_*=\sum_jn_j/g_j^*.
\]
Termwise $g_j^*\geq c_sg_j$, where
$c_s=\min\{1,s_*^{-2}\}\leq1$.
Hence $H_*^{-1}\geq c_sH^{-1}$ and
\[
\min\{1,H_*^{-1}\}\geq c_s\min\{1,H^{-1}\}.
\]
The fixed-trace covariance and projector lower bounds in
Theorem~\ref{thm:v2-finite-lower} now prove
\eqref{v2:eq:amplitude-shape-lower}--\eqref{v2:eq:amplitude-projector-lower}.
The lower experiment fixes the amplitudes at an admissible value;
making them unknown in the larger model cannot reduce its minimax risk.
\section{Shared random grids and a noiseless dense regime}
\label{sec:shared-dense}

This section distinguishes one grid shared by all arrays from grids redrawn
independently for each array.  In both cases the times are observed and are
independent of every latent array.  Put
\[
 M=\sum_{j=1}^J n_jk_j,\qquad
 w_j=\frac{n_jk_j}{M},\qquad
 g_\alpha=\Gamma(2\alpha+1),
\]
where $\Gamma$ is Euler's gamma function.  The integers $k_j$ are the known
effective-rank class bounds, not estimates of the actual channel ranks.
All statements in this section about upper bounds assume zero measurement
noise.

\subsection{Nearest-neighbor reconstruction}

For a grid $T=(T_1,\ldots,T_p)$, let $\ell_T(t)$ be the index of a nearest
sampled point to $t$, breaking ties by the smallest index.  Define
\[
 d_T(t)=\min_{1\leq\ell\leq p}|t-T_\ell|,
 \qquad
 (R_T f)(t)=f(T_{\ell_T(t)}).
\]
The reconstruction is piecewise constant on the observed grid's Voronoi
cells and is computable from the noiseless observations.  It need not be
an orthogonal projection.  Write
\[
 C_T=\Cov(R_T Z\mid T),\qquad \rho_T=\tr C_T,
\]
where $Z$ is the reference $D$-variate Gaussian curve with covariance $C$.

\begin{lemma}[Random-grid reconstruction error]
\label{shared:reconstruction}
Suppose $\sup_t\E\norm{Z(t)}^2\leq V$ and
$\E\norm{Z(t)-Z(s)}^2\leq L|t-s|^{2\alpha}$, with
$0<\alpha\leq1$.  For every deterministic grid,
\[
 \rho_T\leq V,
 \qquad
 \norm{C_T-C}_{\HS}^2
 \leq4VL\int_0^1 d_T(t)^{2\alpha}\,dt.
\]
If the $p\geq1$ grid points are independent uniform observations, then
\begin{equation}
 \E_T\norm{C_T-C}_{\HS}^2
 \leq4VLg_\alpha p^{-2\alpha}.
 \label{shared:reconstruction-risk}
\end{equation}
\end{lemma}

\begin{proof}
For a fixed grid set $U=R_TZ$ and
$a_T=\E\norm{U-Z}^2$.  The increment condition gives
$a_T\leq L\int_0^1d_T(t)^{2\alpha}\,dt$, while
$\E\norm{U}^2\leq V$ and $\E\norm{Z}^2\leq V$.  The identity
\[
 U\otimes U-Z\otimes Z
 =(U-Z)\otimes U+Z\otimes(U-Z)
\]
and Cauchy--Schwarz yield
\[
 \norm{C_T-C}_{\HS}
 \leq\sqrt{a_T}\left\{\sqrt{\E\norm{U}^2}
                  +\sqrt{\E\norm{Z}^2}\right\}
 \leq2\sqrt{Va_T}.
\]
Also $\rho_T=\int_0^1\E\norm{Z(T_{\ell_T(t)})}^2\,dt\leq V$.

For every fixed $t\in[0,1]$ and $0\leq r\leq1$, the interval
$[t-r,t+r]\cap[0,1]$ has length at least $r$.  Consequently
\[
 \Prob\{d_T(t)>r\}
 =\bigl(1-|[t-r,t+r]\cap[0,1]|\bigr)^p
 \leq(1-r)^p\leq e^{-pr}.
\]
Since $d_T(t)\leq1$, tail integration gives
\[
 \E_T d_T(t)^{2\alpha}
 \leq\int_0^\infty 2\alpha r^{2\alpha-1}e^{-pr}\,dr
 =g_\alpha p^{-2\alpha}.
\]
Integrating over $t$ proves \eqref{shared:reconstruction-risk}.
\end{proof}

\subsection{One random grid shared by all arrays}

Draw $T_1,\ldots,T_p$ independently and uniformly on $[0,1]$ once, and
use exactly these points for every array, channel, component, and group.
For the noiseless reconstructed channel curves
$\widetilde X^j_{ia}=R_TX^j_{ia}$, consider
\begin{equation}
 \widehat C_T
 =\sum_{j=1}^J\frac{w_j}{n_j}
   \sum_{i=1}^{n_j}\sum_{a=1}^{q_j}
   \widetilde X^j_{ia}\otimes\widetilde X^j_{ia}.
 \label{shared:estimator}
\end{equation}
Let $\widehat P_T$ be a measurable rank-one leading eigenprojector of
$\widehat C_T$, with a fixed measurable convention in case of a tie.

\begin{theorem}[Noiseless shared-random-grid minimax order]
\label{shared:main}
In the shared-grid experiment just defined, with
$b_j=\tr(A_j^2)\leq1/k_j$ and $\tr A_j=1$, the estimator
\eqref{shared:estimator} satisfies
\begin{equation}
 \E\norm{\widehat C_T-C}_{\HS}^2
 \leq\frac{2V^2}{M}+4VLg_\alpha p^{-2\alpha}.
 \label{shared:upper}
\end{equation}
If $\lambda_1(C)-\lambda_2(C)\geq\delta>0$, then
\begin{equation}
 \E\norm{\widehat P_T-P_1(C)}_{\HS}^2
 \leq\min\left\{2,\frac4{\delta^2}
       \left(\frac{2V^2}{M}+4VLg_\alpha p^{-2\alpha}\right)\right\}.
 \label{shared:projector-upper}
\end{equation}

For the lower bounds, assume additionally
$V\geq3$, $L\geq8\pi^2$, $0<\tau_0\leq1$,
$0<\delta\leq1/2$, and integer $1\leq k_j\leq q_j$.
Over the manuscript's corresponding parameter class, the minimax risks
for covariance and leading-projector estimation are both at least
\begin{equation}
 \frac3{8192}\left(M^{-1}+p^{-2\alpha}\right).
 \label{shared:lower}
\end{equation}
This remains true in the subclass $\tr C=1$.
Thus, with the displayed class constants and gap controlled, both losses
have minimax order $M^{-1}+p^{-2\alpha}$.
\end{theorem}

\begin{proof}
Condition on the shared grid.  The reconstructed arrays are independent,
centered Gaussian arrays with covariance $A_j\otimes C_T$.  The Gaussian
partial-trace identity therefore gives the exact conditional risk
\begin{align*}
 \E\bigl[\norm{\widehat C_T-C}_{\HS}^2\mid T\bigr]
 ={}&\norm{C_T-C}_{\HS}^2\\
 &+\sum_j\frac{w_j^2b_j}{n_j}
       \left\{\rho_T^2+\norm{C_T}_{\HS}^2\right\}.
\end{align*}
Positivity implies $\norm{C_T}_{\HS}^2\leq\rho_T^2\leq V^2$, and
\[
 \sum_j\frac{w_j^2b_j}{n_j}
 \leq\sum_j\frac{n_jk_j}{M^2}=\frac1M.
\]
Taking expectation and using Lemma~\ref{shared:reconstruction} proves
\eqref{shared:upper}.  The global variational eigengap inequality
\[
 \norm{\widehat P-P_1(C)}_{\HS}^2
 \leq\frac4{\delta^2}\norm{\widehat C-C}_{\HS}^2
\]
and the bound $\norm{\widehat P-P_1(C)}_{\HS}^2\leq2$ prove
\eqref{shared:projector-upper}.

For the lower bound, Corollary~\ref{lower:latent} gives
$3/(4096M)$ for covariance loss and $3/(1024M)$ for projector loss.
Its latent-coefficient experiment is more informative than the present
experiment, and revealing parameter-independent random times does not
alter the divergence calculation.
The deterministic hypercube construction in
Theorem~\ref{lower:coverage}, applied with the number of independent
design draws equal to $p$, supplies a lower bound of at least
$p^{-2\alpha}/1024$ for either loss.  This uses only the weaker of the
coverage constants established there.  In particular, the alternatives
are fixed before the grid is drawn; there is no design-dependent choice
of parameters.  Taking the maximum of the sampling and coverage bounds
and then half their sum gives \eqref{shared:lower} for both losses.
\end{proof}

\begin{remark}[What is and is not shared]
The result concerns a single grid reused for all observed curves.  The
$p^{-2\alpha}$ term does not decrease with the number of arrays because
those arrays do not supply new observation locations.  The expectation
in the theorem includes the random grid as well as the latent data.
No maximum-spacing bound, conditioning on a favorable grid event, or
logarithmic spacing penalty is needed for this integrated loss.
\end{remark}

\subsection{Fresh grids: nearest-neighbor reconstruction in a dense regime}

Now draw $p_j\geq1$ independent uniform times separately for every
array in group $j$, shared only across that array's channels and
functional components.  Write $T_i^j$ for its grid.  Reconstruct each
channel using its own nearest-neighbor map and use
\[
 \widehat C_{\mathrm{NN}}
 =\sum_j\frac{w_j}{n_j}\sum_i\sum_a
   (R_{T_i^j}X^j_{ia})\otimes(R_{T_i^j}X^j_{ia}).
\]

\begin{corollary}[A sufficient noiseless dense regime for fresh grids]
\label{shared:fresh-dense}
In this fresh-grid noiseless experiment,
\begin{equation}
 \E\norm{\widehat C_{\mathrm{NN}}-C}_{\HS}^2
 \leq\frac{2V^2}{M}
       +4VLg_\alpha\sum_jw_jp_j^{-2\alpha}.
 \label{shared:fresh-upper}
\end{equation}
In particular, if
\begin{equation}
 \min_jp_j\geq M^{1/(2\alpha)},
 \label{shared:fresh-density}
\end{equation}
then the covariance risk is at most
$\{2V^2+4VLg_\alpha\}/M$.  More generally, the same order holds when
$\sum_jw_jp_j^{-2\alpha}\lesssim M^{-1}$.
Under the lower-bound class conditions of
Theorem~\ref{shared:main}, Corollary~\ref{lower:latent} proves that
this $M^{-1}$ order is minimax.  The same conclusion holds for
leading-projector loss with a fixed positive gap.
Condition~\eqref{shared:fresh-density} is sufficient; it is not asserted
to be a necessary density threshold.
\end{corollary}

\begin{proof}
Condition on the collection $\mathcal T$ of all grids, and denote the
covariance of each reconstructed reference process by $C_{T_i^j}$.
The conditional mean of the estimator is
\[
 \overline C_{\mathcal T}
 =\sum_j\frac{w_j}{n_j}\sum_i C_{T_i^j}.
\]
Conditional array independence and the same partial-trace identity as
above bound the conditional variance by $2V^2/M$.
The squared norm is convex and the nonnegative weights $w_j/n_j$ sum
to one, so
\[
 \norm{\overline C_{\mathcal T}-C}_{\HS}^2
 \leq\sum_j\frac{w_j}{n_j}\sum_i
       \norm{C_{T_i^j}-C}_{\HS}^2.
\]
Apply Lemma~\ref{shared:reconstruction} to each grid and then average.
This proves \eqref{shared:fresh-upper}, including both the conditional
reconstruction bias and the variation of the random conditional mean.
The density condition makes the final sum at most $M^{-1}$.
The lower bound and projector conclusions follow as stated.
\end{proof}

\begin{remark}[The sparse problem remains distinct]
The nearest-neighbor bound by itself has a nonvanishing reconstruction
term when every $p_j$ is fixed.  It does not imply a minimax
discretization floor for fresh grids: the pair and masked estimators in
the preceding sections use information at new locations across arrays.
\end{remark}
\section{Fresh grids: an unbiased pair estimator}
\label{pair:sec}

Throughout this section, the observation grid is independently redrawn for
each replicated array and is shared by its channels and functional
coordinates. The observation times are independent and uniform on
$[0,1]$, independent of the centered latent Gaussian arrays and of the
measurement errors. Assume $p_j\ge2$ in every group used by the estimator.
The covariance and regularity assumptions are those of the model:
$\Cov(X_i^j)=A_j\otimes C$, $\tr A_j=1$,
$b_j:=\tr(A_j^2)\le1/k_j$,
$\sup_t\E\norm{Z(t)}^2\le V$, and
$\E\norm{Z(t)-Z(s)}^2\le L|t-s|^{2\alpha}$ for
$0<\alpha\le1$. Measurement noise has variance $\sigma_j^2$ per scalar
coordinate and is independent across observation indices.

\subsection{Construction and projection bias}

For any integer $m\ge1$, divide $[0,1]$ into $m$ equal intervals $I_b$
and put $\phi_b=\sqrt m\,\mathbf1_{I_b}$. Endpoints can be assigned by
a fixed convention. Let $P_m$ be the orthogonal projection onto their
span, coordinatewise on $\mathcal H_D=L^2([0,1];\R^D)$, and write
$C_m=P_mCP_m$. The coefficient dimension is $Dm$.
For observation $\ell$ of one array, define the $q_j\times Dm$ matrix
\begin{equation}
 (\mathsf B_{i\ell}^j)_{a,(b,d)}
 =\phi_b(T_{i\ell}^j)Y_{ia,d,\ell}^j.
 \label{pair:designmatrix}
\end{equation}
Use the ordered-pair statistic
\begin{equation}
 \mathcal T_{i,m}^j
 =\frac1{p_j(p_j-1)}
   \sum_{\ell\ne h}(\mathsf B_{i\ell}^j)^\top\mathsf B_{ih}^j.
 \label{pair:statistic}
\end{equation}
The ordered sum makes the matrix symmetric. The resolution $m$ is not
restricted to be at most $p_j$.

\begin{proposition}[Unbiasedness under fresh random sampling]
\label{pair:mean}
For every group and resolution,
\begin{equation}
 \E\mathcal T_{i,m}^j=C_m.
 \label{pair:expectation}
\end{equation}
This target does not depend on $p_j$, $A_j$ or $\sigma_j^2$.
\end{proposition}

\begin{proof}
Suppress the array and group indices and condition on the entire
latent array $X$. The matrices $\mathsf B_\ell$ are then independent and
identically distributed, with mean
\[
 \mathsf U_{a,(b,d)}
 =\int_0^1\phi_b(t)X_{a,d}(t)\,dt.
\]
The zero-mean measurement errors do not contribute to this conditional
mean. Distinct indices therefore give
$\E[\mathsf B_\ell^\top\mathsf B_h\mid X]
=\mathsf U^\top\mathsf U$.
The projected latent array has covariance $A\otimes C_m$, and
$\tr A=1$, so $\E\mathsf U^\top\mathsf U=C_m$.
\end{proof}

Pairing distinct observation indices removes noise bias without
subtracting a diagonal correction. Noise still contributes to variance.
The argument assumes independent observation errors at those indices;
it does not extend unchanged to temporally correlated measurement noise.

\begin{lemma}[Orthogonal histogram approximation]
\label{pair:projection}
Define $c_\alpha=(2\alpha+1)(2\alpha+2)$. Then
\begin{equation}
 e_m:=\E\norm{Z-P_mZ}_{\mathcal H_D}^2
 \le\frac{L}{c_\alpha}m^{-2\alpha},
 \qquad
 \norm{C-C_m}_{\HS}^2
 \le B_m^{\rm pair}:=\frac{2VL}{c_\alpha}m^{-2\alpha}.
 \label{pair:bias}
\end{equation}
\end{lemma}

\begin{proof}
The within-bin variance identity yields
\[
 e_m
 =\sum_b\frac1{2|I_b|}\int_{I_b}\int_{I_b}
      \E\norm{Z(t)-Z(s)}^2\,dt\,ds.
\]
For an interval of length $h$,
\[
 \int_I\int_I|t-s|^{2\alpha}\,dt\,ds
 =\frac{2h^{2\alpha+2}}{(2\alpha+1)(2\alpha+2)}.
\]
Summing over the equal bins proves the first inequality.
Put $Q_m=I-P_m$ and $R=\tr C\le V$. Orthogonality of the covariance
blocks gives
\[
 \norm{C-P_mCP_m}_{\HS}^2
 =2\norm{P_mCQ_m}_{\HS}^2+\norm{Q_mCQ_m}_{\HS}^2.
\]
Since $C$ is positive, factoring through $C^{1/2}$ gives
$\norm{P_mCQ_m}_{\HS}^2
\le\tr(P_mCP_m)\tr(Q_mCQ_m)=(R-e_m)e_m$.
Also $\norm{Q_mCQ_m}_{\HS}^2\le e_m^2$.
Thus the squared covariance bias is at most
$2Re_m-e_m^2\le2Ve_m$.
\end{proof}

\subsection{A dimension-explicit variance bound}

\begin{proposition}[Variance of one random-grid pair statistic]
\label{pair:variance}
For one array, with its group index suppressed, let
$v(m)=\E\norm{\mathcal T_m-C_m}_F^2$. Then
\begin{align}
 v(m)\le{}&2bV^2
 +\frac{4m}{p}\bigl\{(1+2b)V^2+D\sigma^2V\bigr\}
 \notag\\
 &+\frac{2m^2}{p(p-1)}
 \bigl\{(1+2b)V^2+2D\sigma^2V+qD^2\sigma^4\bigr\}.
 \label{pair:variance-bound}
\end{align}
\end{proposition}

\begin{proof}
Given the entire latent array, put
$\mathsf E_\ell=\mathsf B_\ell-\mathsf U$.
These are conditionally independent and centered. The exact
decomposition is
\begin{align}
 \mathcal T_m={}&\mathsf U^\top\mathsf U
 +\frac1p\sum_{\ell=1}^p
   (\mathsf U^\top\mathsf E_\ell+
    \mathsf E_\ell^\top\mathsf U)
 \notag\\
 &+\frac1{p(p-1)}\sum_{\ell\ne h}
      \mathsf E_\ell^\top\mathsf E_h.
 \label{pair:hoeffding}
\end{align}
After centering the first term by $C_m$, the three terms are mutually
orthogonal in $L^2$ with the Frobenius inner product. The second and
third terms are conditionally orthogonal because the order-two kernel
in the third term has zero expectation in either argument.

Write $R_m=\tr C_m$ and $Q_m^*=\norm{C_m}_{\HS}^2$.
The Gaussian fourth-moment calculation for the true coefficient matrix
gives
\[
 \E\norm{\mathsf U^\top\mathsf U-C_m}_F^2
 =b(R_m^2+Q_m^*)\le2bV^2.
\]
For the linear term in \eqref{pair:hoeffding}, conditional centering and
$\norm{H+H^\top}_F^2\le4\norm H_F^2$ give
\begin{align*}
 \frac1p\E\norm{\mathsf U^\top\mathsf E_1+
                     \mathsf E_1^\top\mathsf U}_F^2
 &\le\frac4p\E\norm{\mathsf U^\top\mathsf E_1}_F^2\\
 &\le\frac4p\E\norm{\mathsf U^\top\mathsf B_1}_F^2.
\end{align*}
The histogram leverage is $\sum_b\phi_b(t)^2=m$ almost everywhere.
The Gaussian fourth-moment identity therefore gives the exact formula
\begin{equation}
 \E\norm{\mathsf U^\top\mathsf B_1}_F^2
 =m\left\{bR_m\tr C+(1+b)\norm{P_mC}_{\HS}^2
              +D\sigma^2R_m\right\}.
 \label{pair:linear-moment}
\end{equation}
For clarity, at a fixed time $t$ the signal contractions are
\[
 bR_m\tr K(t,t)\quad\text{and}\quad
 (1+b)\norm{\Cov(P_mZ,Z(t))}_F^2.
\]
The independent-noise contraction is $D\sigma^2R_m$.
Integration in $t$ gives \eqref{pair:linear-moment}.
Using $R_m\le V$, $\tr C\le V$ and
$\norm{P_mC}_{\HS}^2\le V^2$ proves the middle contribution in
\eqref{pair:variance-bound}.

For the final term, use the symmetric canonical kernel
\[
 h(\mathsf E_1,\mathsf E_2)
 =\tfrac12(\mathsf E_1^\top\mathsf E_2+
            \mathsf E_2^\top\mathsf E_1).
\]
Its variance contribution is exactly
$2\E\norm h_F^2/[p(p-1)]$. Symmetrization contracts Frobenius norm.
Let $W$ be the latent channel Gram matrix,
$W_{ab}=\ip{X_a}{X_b}_{\mathcal H_D}$, and define
\[
 S(X)=\E[\mathsf E_1\mathsf E_1^\top\mid X]
 =mW+mD\sigma^2I_q-\mathsf U\mathsf U^\top.
\]
It is a conditional covariance matrix, so
$0\preceq S(X)\preceq m(W+D\sigma^2I_q)$.
Conditional independence gives
\[
 \E[\norm{\mathsf E_1^\top\mathsf E_2}_F^2\mid X]
 =\tr\{S(X)^2\}
 \le m^2\tr(W+D\sigma^2I_q)^2.
\]
For positive matrices $S\preceq T$, the inequality
$\tr(S^2)\le\tr(T^2)$ follows from
$\tr\{(T-S)(T+S)\}\ge0$.
The remaining Gaussian contractions are
\[
 \E\tr(W^2)=b(\tr C)^2+(1+b)\norm C_{\HS}^2,
 \qquad \E\tr W=\tr C.
\]
Thus
\[
 \E\tr(W+D\sigma^2I_q)^2
 \le(1+2b)V^2+2D\sigma^2V+qD^2\sigma^4,
\]
which proves the final contribution and completes the proof.
\end{proof}

\begin{remark}[The shared-time design cost]
The terms of orders $m/p$ and $m^2/p^2$ in
\eqref{pair:variance-bound} contain a signal contribution that does not
vanish as $b\to0$. All channels of an array reuse the same random
observation times. Channel replication does not make that design
randomness independent. Sampling separate times in each channel would
define a different experiment.
\end{remark}

\subsection{Heterogeneous pooling and eigenspaces}

Replace $b_j$ by $1/k_j$ in \eqref{pair:variance-bound} and define
\begin{align}
 a_j^{\rm pair}(m)={}&\frac{2V^2}{k_j}
 +\frac{4m}{p_j}
     \bigl\{(1+2/k_j)V^2+D\sigma_j^2V\bigr\}
 \notag\\
 &+\frac{2m^2}{p_j(p_j-1)}
     \bigl\{(1+2/k_j)V^2+2D\sigma_j^2V
                        +q_jD^2\sigma_j^4\bigr\}.
 \label{pair:proxy}
\end{align}
Let
\[
 \overline{\mathcal T}_{j,m}
 =\frac1{n_j}\sum_{i=1}^{n_j}\mathcal T_{i,m}^j,
 \qquad
 w_j(m)=\frac{n_j/a_j^{\rm pair}(m)}{\sum_\ell n_\ell/a_\ell^{\rm pair}(m)},
 \qquad
 \widetilde C_m=\sum_jw_j(m)\overline{\mathcal T}_{j,m}.
\]
Let $\Pi_V$ denote projection onto the positive Hilbert--Schmidt
operators with norm at most $V$; in finite coordinates it takes the
positive part and then clips its Frobenius norm to $V$.
Set $\widehat C_m=\Pi_V(\widetilde C_m)$.

\begin{theorem}[Fresh-grid upper bound]
\label{pair:pooled}
Under the assumptions above,
\begin{equation}
 \E\norm{\widehat C_m-C}_{\HS}^2
 \le\min\left\{2V^2,
 B_m^{\rm pair}+\left(\sum_j\frac{n_j}{a_j^{\rm pair}(m)}\right)^{-1}\right\}.
 \label{pair:pooled-risk}
\end{equation}
If the leading eigengap of $C$ is at least $\delta>0$, a leading
projector $\widehat P_m$ of the clipped estimate satisfies
\begin{equation}
 \E\norm{\widehat P_m-P_1(C)}_{\HS}^2
 \le\min\left\{2,\frac4{\delta^2}
 \left[B_m^{\rm pair}+\left(\sum_j\frac{n_j}{a_j^{\rm pair}(m)}\right)^{-1}\right]\right\}.
 \label{pair:projector-risk}
\end{equation}
\end{theorem}

\begin{proof}
Fresh independent grids and independent latent arrays make all
single-array statistics independent across arrays. They have the same
expectation $C_m$. For any deterministic weights summing to one,
\[
 \E\norm{\widetilde C_m-C}_{\HS}^2
 =\norm{C_m-C}_{\HS}^2+
   \sum_j\frac{w_j(m)^2v_j(m)}{n_j}.
\]
Proposition~\ref{pair:variance} bounds $v_j(m)$ by $a_j^{\rm pair}(m)$.
The stated weights make the resulting variance bound equal to
$(\sum_jn_j/a_j^{\rm pair}(m))^{-1}$. Projection contracts distance to the true
positive operator $C$, since $\norm C_{\HS}\le\tr C\le V$.
Two positive operators of HS norm at most $V$ have squared distance
at most $2V^2$.

For the projector claim, write $P=P_1(C)$ and
$\widehat P=\widehat P_m$. The eigengap and the variational principle
give
\[
 \frac\delta2\norm{P-\widehat P}_{\HS}^2
 \le\ip{C}{P-\widehat P}_{\HS}
 \le\ip{C-\widehat C_m}{P-\widehat P}_{\HS}.
\]
Cauchy--Schwarz yields
$\norm{P-\widehat P}_{\HS}^2
\le4\delta^{-2}\norm{C-\widehat C_m}_{\HS}^2$.
Rank-one projector distance is at most two.
A fixed measurable leading-vector convention handles ties and a zero
clipped estimate; for example, retain the leading vector selected from
the raw finite matrix before clipping.
\end{proof}

\begin{corollary}[Consistency with a fixed number of observations]
\label{pair:fixedp}
For one group with fixed $p\ge2$ and fixed
$q,k,D,\sigma,V,L,\alpha$, take $m_n\to\infty$ with $m_n^2/n\to0$.
Then the covariance estimate is consistent in squared HS risk.
With $m_n\asymp n^{1/(2\alpha+2)}$, its risk is
$O(n^{-\alpha/(\alpha+1)})$.
At a fixed positive leading gap the same conclusion holds for
projector risk.
\end{corollary}

\begin{proof}
For these fixed parameters, $a^{\rm pair}(m)=O(1+m+m^2)$, whereas
$B_m^{\rm pair}=O(m^{-2\alpha})$. Substitute in
Theorem~\ref{pair:pooled}.
\end{proof}

This elementary consistency result is not claimed to be minimax.
The Haar construction in the next section improves its sparse-design
rate. The conclusion that the risk can tend to zero at fixed
$p\ge2$ uses fresh grids and does not apply to a single finite grid
reused by every array.

\begin{corollary}[A sufficient noisy dense-design regime]
\label{pair:dense}
Let $M=\sum_jn_jk_j$ and
$m_0=\lceil M^{1/(2\alpha)}\rceil$. Suppose $p_j\ge2$ and,
for a fixed $c>0$,
\begin{equation}
 \max_j\frac{k_jm_0}{p_j}\le c,
 \qquad
 \max_j\frac{D\sigma_j^2}{V}\frac{m_0}{p_j}
                      \sqrt{q_jk_j}\le c.
 \label{pair:dense-condition}
\end{equation}
Using resolution $m_0$ and the simple weights $w_j=n_jk_j/M$ gives
\begin{equation}
 \E\norm{\widehat C-C}_{\HS}^2
 \le\frac1M
 \left\{\frac{2VL}{(2\alpha+1)(2\alpha+2)}
              +V^2(2+16c+24c^2)\right\}.
 \label{pair:dense-risk}
\end{equation}
The corresponding fixed-gap projector upper bound has the same order.
Under the richness conditions of Theorem~\ref{lower:stochastic}, that
sampling lower bound matches the $M^{-1}$ order in this regime.
\end{corollary}

\begin{proof}
For one group put $x=m_0/p$ and $\zeta=D\sigma^2/V$.
Since $p\ge2$, $p/(p-1)\le2$, and $1+2/k\le3$, the proxy satisfies
\[
 \frac{k\,a^{\rm pair}(m_0)}{V^2}
 \le2+12kx+4k\zeta x+12kx^2+8k\zeta x^2
                         +4qk\zeta^2x^2.
\]
Condition~\eqref{pair:dense-condition} gives $kx\le c$ and
$\zeta x\sqrt{qk}\le c$.
Because $q\ge k\ge1$, it follows that
$k\zeta x\le c$, $kx^2\le c^2$,
$k\zeta x^2\le c^2$, and $qk\zeta^2x^2\le c^2$.
Consequently
$a_j^{\rm pair}(m_0)\le V^2(2+16c+24c^2)/k_j$.
The class weights give
\[
 \sum_j\frac{w_j^2v_j(m_0)}{n_j}
 \le\frac{V^2(2+16c+24c^2)}M.
\]
Also $m_0^{-2\alpha}\le M^{-1}$. Add the approximation bound and
apply clipping. The projector conclusion follows as in
Theorem~\ref{pair:pooled}.
\end{proof}

The density conditions in \eqref{pair:dense-condition} are sufficient,
not necessary. In particular, nearest-neighbor reconstruction gives a
weaker sufficient density condition in the noiseless experiment.
No adaptive-pilot theorem is asserted here: random-design statistics
are Gaussian mixtures, so the Gaussian-only fourth-moment constant of
the fixed-grid pilot argument cannot be reused without a new proof.
\section{A sharper sparse-design upper bound from Haar blocks}
\label{hc:sec}

Retain the fresh-grid experiment of Section~\ref{pair:sec} and
$p_j\ge2$. The full square histogram matrix spends variance on all
pairs of fine coefficients. Positivity of the latent covariance gives
stronger control of interactions between two fine Haar levels, which
allows a smaller set of coefficient pairs to be retained.

\subsection{Level energies and a covariance mask}

Let $Q_0$ project onto the constant scalar Haar function, and for
$j\ge1$ let $Q_j$ project onto the Haar wavelets at resolution $j-1$.
Apply each projection coordinatewise on $\mathcal H_D$. Their scalar
dimensions are
\[
 d_0=1,\qquad d_j=2^{j-1}\ (j\ge1),\qquad
 \sum_{j=0}^r d_j=2^r.
\]
The sum of squared scalar Haar functions in level $j$ is $d_j$
almost everywhere. Put
\[
 \xi_j=\tr(Q_jCQ_j),\qquad
 \rho=2^{-2\alpha},\qquad
 T_\alpha=\max\left\{V,
       \frac{2^{2\alpha}L}{(2\alpha+1)(2\alpha+2)}\right\}.
\]
For an integer $r\ge0$, define the Hilbert--Schmidt orthogonal mask
\begin{equation}
 \mathcal S_r(B)=\sum_{j+k\le r}Q_jBQ_k.
 \label{hc:mask}
\end{equation}
It retains a symmetric set of blocks and hence preserves
self-adjointness, but need not preserve positivity. Its range lies in
the full Haar coefficient space through level $r$, of dimension
$D2^r$.

\begin{lemma}[Haar covariance approximation]
\label{hc:bias}
For every $j\ge0$, $\xi_j\le T_\alpha\rho^j$, and
\begin{equation}
 \norm{C-\mathcal S_r(C)}_{\HS}^2
 \le\mathcal B_r
 :=T_\alpha^2\rho^{r+1}
   \left\{\frac{r+2}{1-\rho}
                     +\frac{\rho}{(1-\rho)^2}\right\}.
 \label{hc:bias-bound}
\end{equation}
For fixed $\alpha>0$, this bound is of order
$(r+1)2^{-2\alpha r}$.
\end{lemma}

\begin{proof}
The constant level has $\xi_0\le V$. For $j\ge1$, the level is
orthogonal to the histogram space with $2^{j-1}$ bins.
Lemma~\ref{pair:projection} therefore gives
\[
 \xi_j\le\frac{L}{(2\alpha+1)(2\alpha+2)}
                           2^{-2\alpha(j-1)}.
\]
This proves the stated energy bound.
Positivity of $C$ and a factorization through $C^{1/2}$ give
\[
 \norm{Q_jCQ_k}_{\HS}^2\le\xi_j\xi_k.
\]
The Haar blocks are orthogonal in HS inner product and complete in
that operator space, so
\begin{align*}
 \norm{C-\mathcal S_r(C)}_{\HS}^2
 &=\sum_{j+k>r}\norm{Q_jCQ_k}_{\HS}^2\\
 &\le T_\alpha^2\sum_{s=r+1}^{\infty}(s+1)\rho^s.
\end{align*}
Summing the geometric series and its derivative yields
\eqref{hc:bias-bound}.
\end{proof}

\subsection{A masked pair estimator}

Use the full Haar basis through level $r$ in place of the histogram
basis in \eqref{pair:designmatrix}. For one array define
\begin{equation}
 \mathcal T_r
 =\mathcal S_r\left\{
      \frac1{p(p-1)}\sum_{\ell\ne h}
                    \mathsf B_\ell^\top\mathsf B_h\right\}.
 \label{hc:estimator}
\end{equation}
Here and in the calculations below, $\mathcal S_r$ is equivalently
the corresponding block mask on the finite coefficient matrix.
The expectation is exactly $\mathcal S_r(C)$, by the conditional
unbiasedness argument of Proposition~\ref{pair:mean}.

\begin{proposition}[Variance of the masked statistic]
\label{hc:variance}
Let $b=\tr(A^2)$ and
$v(r)=\E\norm{\mathcal T_r-\mathcal S_r(C)}_F^2$.
Define the number of retained scalar time-basis pairs
\begin{equation}
 N_r=\sum_{j+k\le r}d_jd_k=2^r(1+r/2).
 \label{hc:pair-count}
\end{equation}
Then
\begin{align}
 v(r)\le{}&2bV^2
 +\frac{4\,2^r}{p}
       \bigl\{(1+2b)V^2+D\sigma^2V\bigr\}
 \notag\\
 &+\frac{2N_r}{p(p-1)}
       \bigl\{(1+2b)V^2+2D\sigma^2V+qD^2\sigma^4\bigr\}.
 \label{hc:variance-bound}
\end{align}
The full vector-valued coefficient mask retains $D^2N_r$ matrix
entries; the displayed noise contractions already account for $D$.
\end{proposition}

\begin{proof}
Condition on the latent array. Set
$\mathsf U=\E[\mathsf B_\ell\mid X]$ and
$\mathsf E_\ell=\mathsf B_\ell-\mathsf U$.
Applying $\mathcal S_r$ to the decomposition
\eqref{pair:hoeffding} preserves the orthogonality of the three
centered terms. We bound them separately.

For the full-curve term, the mask contracts HS norm. With
$P_{\le r}=\sum_{j=0}^{r}Q_j$, the unmasked true coefficient covariance
is $P_{\le r}CP_{\le r}$, whose trace is at most $V$.
The Gaussian partial-trace identity therefore bounds this variance
contribution by $2bV^2$.

For the linear term, write $\mathsf U_j$ and
$\mathsf B_{1,k}$ for the columns in levels $j$ and $k$.
The blockwise version of \eqref{pair:linear-moment} is
\begin{equation}
 \E\norm{\mathsf U_j^\top\mathsf B_{1,k}}_F^2
 =d_k\left\{b\xi_j\tr C
       +(1+b)\norm{Q_jC}_{\HS}^2+D\sigma^2\xi_j\right\}.
 \label{hc:linear-block}
\end{equation}
At a fixed observation time the signal contractions are
\[
b\xi_j\tr K(t,t),\qquad
(1+b)\norm{\Cov(Q_jZ,Z(t))}_F^2.
\]
The noise pairing gives
$D\sigma^2\xi_j$. The scalar leverage of the observed level is
$d_k$, and integration gives \eqref{hc:linear-block}.
This calculation does not assume independence of the true Haar
coefficient levels.

Since $C^2\preceq VC$,
$\norm{Q_jC}_{\HS}^2\le V\xi_j$.
Orthogonality of the retained blocks now gives
\begin{align*}
 \E\norm{\mathcal S_r(\mathsf U^\top\mathsf B_1)}_F^2
 &\le\{(1+2b)V+D\sigma^2\}
                       \sum_{j+k\le r}d_k\xi_j\\
 &=\{(1+2b)V+D\sigma^2\}
                       \sum_{j=0}^r2^{r-j}\xi_j\\
 &\le2^r\{(1+2b)V^2+D\sigma^2V\}.
\end{align*}
The last step uses $\sum_j\xi_j=\tr C\le V$.
Conditional centering permits replacing $\mathsf B_1$ by
$\mathsf E_1$ without increasing this squared moment.
Because the mask commutes with transposition, the symmetrized linear
term has variance at most four times this expression divided by $p$.

For the degenerate term, let
$W_{ab}=\ip{X_a}{X_b}_{\mathcal H_D}$ and
$G=W+D\sigma^2I_q$.
Conditional on $X$, the level-$j$ channel covariance satisfies
\[
 S_j:=\E[\mathsf E_{1,j}\mathsf E_{1,j}^\top\mid X]
 =d_jG-\mathsf U_j\mathsf U_j^\top,
 \qquad 0\preceq S_j\preceq d_jG.
\]
The equality uses the constant leverage $d_j$ of a Haar level.
Conditional independence of observation indices $1$ and $2$ gives
\[
 \E[\norm{\mathsf E_{1,j}^\top\mathsf E_{2,k}}_F^2\mid X]
 =\tr(S_jS_k)
 \le d_jd_k\tr(G^2).
\]
No commutation assumption is needed: positivity first gives
$\tr(S_jS_k)\le d_j\tr(GS_k)$ and then
$\tr(GS_k)\le d_k\tr(G^2)$.
Summing the retained orthogonal blocks yields
\[
 \E\norm{\mathcal S_r(\mathsf E_1^\top\mathsf E_2)}_F^2
 \le N_r\E\tr(G^2).
\]
The count is
\[
 N_r=\sum_{j=0}^r d_j2^{r-j}
     =2^r+r2^{r-1}=2^r(1+r/2).
\]
By the Gram-matrix calculation in Proposition~\ref{pair:variance},
\[
 \E\tr(G^2)
 \le(1+2b)V^2+2D\sigma^2V+qD^2\sigma^4.
\]
The symmetric canonical kernel has no greater squared norm than the
masked nonsymmetric product. The order-two U-statistic multiplier is
$2/[p(p-1)]$. This proves the final variance contribution.
\end{proof}

\subsection{Pooling and the remaining logarithmic gap}

For group $j$, let $a_j^{\mathrm{HC}}(r)$ be the right-hand side of
\eqref{hc:variance-bound} with $b_j$ replaced by $1/k_j$:
\begin{align}
 a_j^{\mathrm{HC}}(r)={}&\frac{2V^2}{k_j}
 +\frac{4\,2^r}{p_j}
       \bigl\{(1+2/k_j)V^2+D\sigma_j^2V\bigr\}
 \notag\\
 &+\frac{2\,2^r(1+r/2)}{p_j(p_j-1)}
       \bigl\{(1+2/k_j)V^2+2D\sigma_j^2V
                                  +q_jD^2\sigma_j^4\bigr\}.
 \label{hc:proxy}
\end{align}
Average each group's independent masked statistics, pool with weights
proportional to $n_j/a_j^{\mathrm{HC}}(r)$, and apply $\Pi_V$.

\begin{theorem}[Haar-mask covariance and projector bounds]
\label{hc:pooled}
The resulting estimator satisfies
\begin{equation}
 \E\norm{\widehat C_r-C}_{\HS}^2
 \le\min\left\{2V^2,\mathcal B_r+
       \left(\sum_j\frac{n_j}{a_j^{\mathrm{HC}}(r)}\right)^{-1}
       \right\}.
 \label{hc:pooled-risk}
\end{equation}
At leading gap at least $\delta>0$, its leading projector satisfies
\begin{equation}
 \E\norm{\widehat P_r-P_1(C)}_{\HS}^2
 \le\min\left\{2,\frac4{\delta^2}
    \left[\mathcal B_r+
       \left(\sum_j\frac{n_j}{a_j^{\mathrm{HC}}(r)}\right)^{-1}
    \right]\right\}.
 \label{hc:projector-risk}
\end{equation}
\end{theorem}

\begin{proof}
Every group has target $\mathcal S_r(C)$ and fresh-array independence
gives the exact pre-clipping variance sum. Lemma~\ref{hc:bias} bounds
the squared bias and Proposition~\ref{hc:variance} bounds each
variance. Proxy weights minimize the resulting bound as in
Theorem~\ref{pair:pooled}.
The population masked operator need not be positive; this causes no
problem because the bias--variance identity is used before clipping.
The final projection contracts distance to the positive true $C$.
The fixed-gap variational inequality then proves the projector bound.
\end{proof}

\begin{corollary}[Fixed sparse sampling: a sharp power with a logarithmic gap]
\label{hc:fixedp}
Consider one group with fixed $p\ge2$, fixed
$q,k,D,\sigma,V,L,\alpha$, and $n\to\infty$. Let
\begin{equation}
 r_n=\left\lfloor\frac{\log_2 n}{2\alpha+1}\right\rfloor.
 \label{hc:resolution}
\end{equation}
Then
\begin{equation}
 \E\norm{\widehat C_{r_n}-C}_{\HS}^2
 =O\!\left((1+\log n)n^{-2\alpha/(2\alpha+1)}\right).
 \label{hc:fixedp-rate}
\end{equation}
At a fixed positive leading gap, the same upper rate holds for the
leading projector. If the measurement variance is fixed and strictly
positive, Theorem~\ref{lower:regression} gives a functional lower bound
of order $n^{-2\alpha/(2\alpha+1)}$, under its stated richness conditions.
Thus the polynomial power is matched, while a multiplicative
logarithmic gap remains between the proved upper and lower bounds.
\end{corollary}

\begin{proof}
For fixed model parameters,
$a^{\mathrm{HC}}(r)=O(1+(r+1)2^r)$ and
$\mathcal B_r=O((r+1)2^{-2\alpha r})$.
The chosen resolution satisfies
\[
 2^{r_n}\le n^{1/(2\alpha+1)},\qquad
 2^{-2\alpha r_n}
       \le2^{2\alpha}n^{-2\alpha/(2\alpha+1)},\qquad
 r_n+1=O(1+\log n).
\]
Substitution in Theorem~\ref{hc:pooled} proves the upper bound.
For fixed positive noise, the lower-bound information quantity is
$S=np/\sigma^2$, which is a fixed positive multiple of $n$; its
functional lower bound therefore has the stated power.
\end{proof}

\begin{remark}[Scope of the sparse conclusion]
Corollary~\ref{hc:fixedp} is not an exact minimax theorem. The logarithm
has not been proved necessary, and it has not been removed from the
upper bound. The positive-noise lower comparison does not yield a
matching sparse noiseless lower bound. Nearest-neighbor reconstruction
remains useful for the separately matched noiseless dense regime.
The fresh-grid assumption is essential to the variance reduction by
$n_j$: for a single random grid shared by all arrays, the design
randomness is shared and the same averaging argument does not apply.
\end{remark}
\section{Lower bounds and a one-observation obstruction}
\label{sec:lower}

This section gives self-contained lower bounds for the class in
\eqref{eq:class}, under the richness conditions \eqref{eq:richness}.
In particular, $0<\alpha\leq1$, $V\geq3$, $L\geq8\pi^2$,
$0<\tau_0\leq1$, and $0<\delta\leq1/2$.
Every lower-bound covariance constructed below has trace exactly one.
The notation $M,N_{\rm time},H,S$ is as in \eqref{eq:counts}; in the shared-grid
experiment the coverage bound uses the number $p$ of distinct independent
design draws, rather than counting a reused location once per array.
All alternatives are fixed before the observation times are sampled.

\subsection{Testing reductions}

For two Hilbert-space targets $T_0,T_1$, with squared separation
$d_T^2=\norm{T_0-T_1}^2$, and observation laws $Q_0,Q_1$,
\begin{equation}
 \inf_{\widehat T}\max_{v=0,1}\E_v\norm{\widehat T-T_v}^2
 \geq \frac{d_T^2}{8}\{1-\TV(Q_0,Q_1)\}.
 \label{lower:testing}
\end{equation}
Indeed, classify an estimate by its nearer target. A testing error
requires squared estimation error at least $d_T^2/4$, while the sum of
the two testing-error probabilities is at least $1-\TV(Q_0,Q_1)$.
If the laws are identical, the parallelogram identity instead gives
the stronger lower bound $d_T^2/4$.
We also use Pinsker's inequality
$\TV(Q_0,Q_1)\leq\sqrt{\KL(Q_0\Vert Q_1)/2}$.

We record the hypercube version explicitly. Suppose targets
$T_\theta$, $\theta\in\{-1,1\}^m$, satisfy
\[
 \norm{T_\theta-T_{\theta'}}^2
 \geq a_0\,d_{\rm H}(\theta,\theta'),
\]
where $d_{\rm H}$ is Hamming distance, and every neighboring pair of
observation laws has total variation at most $\eta<1$. Then
\begin{equation}
 \inf_{\widehat T}\sup_\theta
 \E_\theta\norm{\widehat T-T_\theta}^2
 \geq \frac{a_0m}{8}(1-\eta).
 \label{lower:hypercube-testing}
\end{equation}
To see this without an additional testing theorem, decode
$\widehat T$ to its nearest member $T_{\widehat\theta}$ of the finite
hypercube, with a fixed rule for ties. The triangle inequality gives
$\norm{\widehat T-T_\theta}^2
\geq a_0d_{\rm H}(\widehat\theta,\theta)/4$.
Under the uniform prior on the hypercube, pair the alternatives that
differ in a given bit. The mean error probability for that bit is
at least $(1-\eta)/2$. Summing over the $m$ bits proves
\eqref{lower:hypercube-testing}.

\subsection{Sampling and measurement noise}

\begin{theorem}[A stochastic lower bound without grid orthogonality]
\label{lower:stochastic}
Let $p_j\geq1$ and define
\[
 \nu_j=\frac{\sigma_j^2}{p_j},\qquad
 g_j=\frac1{k_j}+\nu_j+q_j\nu_j^2,\qquad
 H=\sum_j\frac{n_j}{g_j}.
\]
For either the independently redrawn grids or the common shared random
grid, the minimax covariance and leading-projector risks satisfy
\begin{align}
 \calR_C&\geq\frac1{12288}\min\{1,H^{-1}\},
 \label{lower:stochastic-cov}\\
 \calR_P&\geq\frac1{3072}\min\{1,H^{-1}\}.
 \label{lower:stochastic-proj}
\end{align}
The argument remains valid for any parameter-independent sampling
locations in $[0,1]$, including deterministic locations.
\end{theorem}

\begin{proof}
Use the orthonormal scalar functions
\[
 e_0(t)=1,\qquad e_1(t)=\sqrt2\sin(2\pi t),
\]
embedded in the first functional component. If $R_\theta$ is planar
rotation by angle $\theta$, put
\[
 G_\theta=R_\theta
 \begin{pmatrix}3/4&0\\0&1/4\end{pmatrix}R_\theta^\top,
 \qquad
 C_\theta=\Cov(W_0e_0+W_1e_1),\quad W\sim N(0,G_\theta).
\]
These processes have trace one and leading gap $1/2$.
Their pointwise variance is at most three, and their increment variance
is at most $8\pi^2|t-s|^2\leq8\pi^2|t-s|^{2\alpha}$.
They therefore belong to the stated class.

For a realized grid in group $j$, let $\Phi$ be the $p_j\times2$
matrix with rows $(e_0(T_\ell),e_1(T_\ell))$. Each row has squared norm
at most three, and consequently
\begin{equation}
 \norm{\Phi}_{\rm op}^2\leq3p_j.
 \label{lower:gram-bound}
\end{equation}
Define $\nu_j^0=\sigma_j^2/(3p_j)$. Consider the more informative
coefficient observation $\mathsf W=\mathsf Z+\mathsf E_0$, where
\[
 \Cov(\operatorname{vec}\mathsf Z)=A_j\otimes G_\theta,
 \qquad
 \Cov(\operatorname{vec}\mathsf E_0)=\nu_j^0I_{2q_j},
\]
and the two matrices are independent. Append the sampling locations,
whose law is independent of the parameter. Conditional on $\Phi$, form
\[
 \mathsf Y=\mathsf W\Phi^\top+\mathsf E_1,
\]
where the rows of $\mathsf E_1$ are independent centered Gaussian
vectors, conditionally independent of $\mathsf W$ given $\Phi$, with covariance
\[
 \sigma_j^2I_{p_j}-\nu_j^0\Phi\Phi^\top\succeq0.
\]
Positivity follows from \eqref{lower:gram-bound}. The two noise
contributions then have total covariance $\sigma_j^2I_{p_j}$ in each
row, and independent rows, so $\mathsf Y$ has exactly the required
sampled-data law. The other functional components contain only
parameter-independent noise and can be appended. This is a
parameter-independent Markov transformation, valid simultaneously for
all arrays. At zero noise both additional noise matrices are zero.
Thus a lower bound for the coefficient experiment is also a lower
bound for the observed random-grid experiment.

For completeness, we derive that coefficient lower bound. Choose
$A_j=P_{r_j}/r_j$, where $P_{r_j}$ projects onto the first $r_j$
channels and $r_j$ is either $k_j$ or $q_j$. Such matrices have trace
one and squared Frobenius norm $1/r_j\leq1/k_j$.
For positive $a,b$, direct expansion of the centered Gaussian
divergence gives
\begin{equation}
 \KL\!\left\{N(0,\operatorname{diag}(a,b))
 \,\middle\Vert\,
 N(0,R_\theta\operatorname{diag}(a,b)R_\theta^\top)\right\}
 =\frac{(a-b)^2}{2ab}\sin^2\theta.
 \label{lower:rotation-kl}
\end{equation}
The determinant terms cancel; the remaining expression is one half of
the inverse-covariance trace minus two. Coordinates with common zero
variance can be removed.

There are $r_j$ independent active channels, each with coefficient
covariance $G_\theta/r_j+\nu_j^0I_2$. Hence one array contributes
$I_j(r_j)\sin^2\theta$ to the divergence, where
\[
 I_j(r)=
 \frac{r}{8(3/4+r\nu_j^0)(1/4+r\nu_j^0)},
 \qquad
 D_j(r):=I_j(r)^{-1}
 =\frac{3}{2r}+8\nu_j^0+8r(\nu_j^0)^2.
\]
Choose $r_j$ to maximize $D_j(r)$ over $r\in\{k_j,q_j\}$.
Writing
\[
 g_j^0=\frac1{k_j}+\nu_j^0+q_j(\nu_j^0)^2,
 \qquad H_0=\sum_j\frac{n_j}{g_j^0},
\]
we have
\[
 \max\{D_j(k_j),D_j(q_j)\}
 \geq\tfrac12\{D_j(k_j)+D_j(q_j)\}
 \geq\frac34g_j^0.
\]
In particular $I_j(r_j)\leq4/(3g_j^0)$.
Take $\theta=\tfrac14\min\{1,H_0^{-1/2}\}$. Independence of the
coefficient arrays and \eqref{lower:rotation-kl} give
\[
 \KL(Q_0\Vert Q_\theta)
 \leq\frac43H_0\theta^2\leq\frac1{12},
 \qquad \TV(Q_0,Q_\theta)<\frac14.
\]
The target distances are
\[
 \norm{C_\theta-C_0}_{\HS}^2=\tfrac12\sin^2\theta,
 \qquad
 \norm{P_1(C_\theta)-P_1(C_0)}_{\HS}^2=2\sin^2\theta.
\]
Since $\theta\leq1/4$ and $\sin\theta\geq\theta/2$, these are at
least $\min\{1,H_0^{-1}\}/128$ and
$\min\{1,H_0^{-1}\}/32$, respectively.
Equation~\eqref{lower:testing} therefore gives constants
$3/4096$ and $3/1024$ in front of $\min\{1,H_0^{-1}\}$.
Finally,
\[
 g_j^0=\frac1{k_j}+\frac{\nu_j}{3}
                  +\frac{q_j\nu_j^2}{9}\geq\frac{g_j}{9},
 \qquad H_0\leq9H,
\]
and so
$\min\{1,H_0^{-1}\}\geq\frac19\min\{1,H^{-1}\}$.
This proves both claims.
\end{proof}

\begin{corollary}[The full-trajectory sampling obstruction]
\label{lower:latent}
For either observation design, with arbitrary independent measurement
noise,
\begin{equation}
 \calR_C\geq\frac3{4096M},\qquad
 \calR_P\geq\frac3{1024M},\qquad M=\sum_jn_jk_j.
 \label{lower:latent-rates}
\end{equation}
\end{corollary}

\begin{proof}
In the preceding rotation family fix $A_j=P_{k_j}/k_j$ and reveal the
latent two-dimensional coefficients without noise. Rescaling active
channels by $\sqrt{k_j}$ reveals $M$ independent $N(0,G_\theta)$
vectors. The actual observation experiment is obtained from these
vectors by appending independent grids, evaluation, and independent
measurement noise. Set $\theta=1/(4\sqrt M)$.
Equation~\eqref{lower:rotation-kl} gives total divergence at most
$(2/3)M\theta^2=1/24$, and hence total variation less than $1/4$.
The same target-separation and testing calculation as above gives
\eqref{lower:latent-rates}.
\end{proof}

\subsection{A fixed smooth hypercube}

The next construction is shared by the coverage and positive-noise
lower bounds. Put $a=1/4$. For an integer $m\geq1$, partition $[0,1]$
into $m$ intervals $I_b$ of length $1/m$ and define
\begin{align}
 h_b(t)&=a m^{-\alpha}
 \sin\{2\pi(mt-b+1)\}\,1_{I_b}(t),
 \label{lower:bumps}\\
 \beta_m&=\norm{h_b}_{L^2}^2
       =\frac{a^2}{2}m^{-(2\alpha+1)},
 \qquad d_m=m\beta_m,\notag\\
 f_\theta&=\frac{1+\sum_{b=1}^m\theta_bh_b}{\sqrt{1+d_m}},
 \qquad C_\theta=f_\theta\otimes f_\theta,
 \qquad \theta\in\{-1,1\}^m.
 \label{lower:cube}
\end{align}
The functions are embedded in the first functional component. Fix
$A_j=P_{k_j}/k_j$ throughout the hypercube.

Each bump has integral zero, and their supports have disjoint
interiors, so $\norm{f_\theta}_{L^2}=1$.
Thus $C_\theta$ has trace one, leading gap one, and
$P_1(C_\theta)=C_\theta$.
The pointwise variance is at most $(1+a)^2$.
The continuous piecewise smooth sum
$F_\theta=\sum_b\theta_bh_b$ has absolute value at most
$am^{-\alpha}$ and global Lipschitz constant
$2\pi a m^{1-\alpha}$. Consequently
\[
 |F_\theta(t)-F_\theta(s)|
 \leq a m^{-\alpha}\min\{2,2\pi m|t-s|\}
 \leq2\pi a|t-s|^\alpha.
\]
The rank-one Gaussian process $Gf_\theta$, $G\sim N(0,1)$, therefore
satisfies the required mean-square increment condition uniformly in
$m$ and $\theta$. All hypercube alternatives belong to the same
fixed functional class.

If $h=d_{\rm H}(\theta,\theta')$, orthogonality of the bumps gives
\[
 \ip{f_\theta}{f_{\theta'}}
 =1-\frac{2\beta_mh}{1+d_m}.
\]
It follows that
\begin{align}
 \norm{C_\theta-C_{\theta'}}_{\HS}^2
 &=\frac{8\beta_mh}{1+d_m}
   -\frac{8\beta_m^2h^2}{(1+d_m)^2}
 \geq\frac{8\beta_m}{(1+d_m)^2}h.
 \label{lower:cube-separation}
\end{align}
The same separation holds for the leading projectors.
If every neighboring pair has total variation at most $\eta$,
\eqref{lower:hypercube-testing} therefore yields, for either loss,
\begin{equation}
 \calR\geq\frac{\beta_mm}{(1+d_m)^2}(1-\eta).
 \label{lower:cube-risk}
\end{equation}

\subsection{Spatial coverage}

\begin{theorem}[A coverage lower bound]
\label{lower:coverage}
For independently redrawn grids, let $N_{\rm time}=\sum_jn_jp_j$.
Then, with arbitrary independent measurement noise,
\begin{equation}
 \calR_C\geq\frac1{512}N_{\rm time}^{-2\alpha},\qquad
 \calR_P\geq\frac1{512}N_{\rm time}^{-2\alpha}.
 \label{lower:coverage-fresh}
\end{equation}
For one iid uniform grid of size $p$ shared by all arrays and groups,
the corresponding bounds are
\begin{equation}
 \calR_C\geq\frac1{512}p^{-2\alpha},\qquad
 \calR_P\geq\frac1{512}p^{-2\alpha}.
 \label{lower:coverage-shared}
\end{equation}
In particular, repeated observations of the same locations do not
multiply the number of independent design draws in this bound.
\end{theorem}

\begin{proof}
Write $N_*=N_{\rm time}$ for independently redrawn grids and $N_*=p$ for the
common shared grid. Use the fixed hypercube
\eqref{lower:bumps}--\eqref{lower:cube}. For neighbors differing in
bit $b$, let $E_b$ be the event that no independent design draw lies
in $I_b$. Then
\[
 \Prob(E_b)=(1-1/m)^{N_*}.
\]
On this event every sampled value of $f_\theta$ equals the
corresponding sampled value of $f_{\theta'}$. Their normalizing
denominators are also identical. Conditional on the times, the
entire observation laws therefore agree on $E_b$, including across
channels, arrays and groups. Adding independent measurement noise
preserves this equality. Since the design distribution is the same
under both parameters,
\[
 1-\TV(Q_\theta,Q_{\theta'})\geq(1-1/m)^{N_*}.
\]
Apply \eqref{lower:cube-risk} and set $m=2N_*$. The probability
factor is at least $1-N_*/m=1/2$. Also $d_m\leq1/32$ and
$\beta_mm=m^{-2\alpha}/32$. Hence, for either loss,
\[
 \calR\geq
 \frac{(2N_*)^{-2\alpha}}{64(33/32)^2}
 \geq\frac4{1089}N_*^{-2\alpha}
 \geq\frac1{512}N_*^{-2\alpha}.
\]
The second inequality uses $0<\alpha\leq1$.
Every alternative was defined on a deterministic partition before
the random times were observed; there is no design-dependent choice
of the parameter in this argument.
\end{proof}

\subsection{A positive-noise functional lower bound}

\begin{theorem}[A regression lower bound inside the covariance model]
\label{lower:regression}
Suppose all $\sigma_j^2>0$ and let
$S=\sum_jn_jp_j/\sigma_j^2$.
For independently redrawn grids, and also for a common shared iid
uniform grid, one has
\begin{equation}
 \calR_C,\ \calR_P
 \geq\frac1{512}
 \min\left\{1,S^{-2\alpha/(2\alpha+1)}\right\}.
 \label{lower:regression-rates}
\end{equation}
\end{theorem}

\begin{proof}
Use the same hypercube and write the rank-one latent array as
\[
 X_{ia}^j(t)=Z_{ia}^j f_\theta(t),\qquad
 Z_i^j\sim N(0,A_j).
\]
Reveal every amplitude vector $Z_i^j$ to the statistician. These
vectors have a joint law independent of $\theta$. Conditional on
amplitudes and sampling times, the observations form a Gaussian
mean-regression experiment with independent errors of variance
$\sigma_j^2$. The conditional divergence of neighboring alternatives
is the sum of squared mean differences divided by twice the
measurement variance. Averaging over amplitudes and times gives
\begin{align}
 \KL(\overline Q_\theta\Vert\overline Q_{\theta'})
 &=\frac12\sum_j\frac{n_jp_j\tr A_j}{\sigma_j^2}
       \norm{f_\theta-f_{\theta'}}_{L^2}^2\notag\\
 &=\frac S2\frac{4\beta_m}{1+d_m}
 \leq a^2S m^{-(2\alpha+1)}.
 \label{lower:regression-kl}
\end{align}
Only the uniform marginal distribution of each sampling location is
needed in this expectation; a common reused grid is therefore
permitted. Conditional measurement errors remain independent even
when times are reused. The actual-data divergence is no larger
than \eqref{lower:regression-kl}, because amplitudes were revealed.

Take
\[
 m=\max\{1,\lceil S^{1/(2\alpha+1)}\rceil\}.
\]
Since $a=1/4$, every neighboring divergence is at most $1/16$, so
the corresponding total variation is at most $\sqrt{1/32}<1/4$.
Equation~\eqref{lower:cube-risk} implies
\[
 \calR\geq\frac{3\beta_mm}{4(1+d_m)^2}.
\]
For $S\geq1$, the choice of $m$ gives
$m\leq2S^{1/(2\alpha+1)}$. Using $\alpha\leq1$ and
$d_m\leq1/32$, the last display is at least
\[
 \frac6{1089}S^{-2\alpha/(2\alpha+1)}.
\]
For $S\leq1$, $m=1$ gives the larger constant $24/1089$.
Both cases imply the conservative constant in
\eqref{lower:regression-rates}.
\end{proof}

\begin{remark}[Why the precision index has no channel multiplier]
The index $S$ in Theorem~\ref{lower:regression} comes from a more
informative experiment revealing the channel amplitudes. Its total
mean squared signal amplitude is
$\E\norm{Z_i^j}^2=\tr A_j=1$. This explains the lack of a $k_j$ or
$q_j$ factor in $S$. It does not assert that the actual observation
experiment loses its channel dependence: that dependence remains in
the stochastic lower bound through $H$.
If any $\sigma_j^2=0$, setting $S=\infty$ makes the displayed
$S$-term zero; no positive-noise testing argument is claimed for a
noiseless group.
\end{remark}

\subsection{One observation time per array}

\begin{proposition}[Exact nonidentifiability when $p_j=1$]
\label{lower:onepoint}
If every array is observed at only one time shared across all its
channels, then for any numbers of arrays and channels and any
independent measurement noise,
\begin{equation}
 \calR_C\geq\frac12,\qquad \calR_P\geq\frac12.
 \label{lower:onepoint-risks}
\end{equation}
This applies to both independently redrawn times and one common
random time.
\end{proposition}

\begin{proof}
In the first functional component set
\[
 f_+(t)=\sqrt2\,|\sin(2\pi t)|,
 \qquad f_-(t)=\sqrt2\sin(2\pi t),
 \qquad C_\pm=f_\pm\otimes f_\pm.
\]
Both functions have unit norm, and they are orthogonal because their
inner-product integrands cancel between the two half intervals.
Their covariance operators have trace one and leading gap one.
The pointwise variances are at most two, and each function is
Lipschitz with constant $2\sqrt2\pi$. Consequently the mean-square
increment bound is at most
$8\pi^2|t-s|^2\leq8\pi^2|t-s|^{2\alpha}$.

Fix any admissible $A_j$ under both alternatives. At one observation
time $t$, the centered Gaussian channel covariance is
$f_+^2(t)A_j=f_-^2(t)A_j$. Thus the conditional observation laws
agree for every possible time, and also after independent
measurement noise is added. The complete data laws, including the
observed times, are identical. In contrast,
\[
 \norm{C_+-C_-}_{\HS}^2
 =\norm{P_1(C_+)-P_1(C_-)}_{\HS}^2=2.
\]
The equal-law form of \eqref{lower:testing} gives $2/4=1/2$ for
both risks.
\end{proof}

\begin{remark}[Scope of the one-time obstruction]
The proposition uses one common time within each replicated array.
If different channels are sampled at different times, their joint
observation can contain off-diagonal covariance values. That is a
different experiment, to which this equal-law example does not
automatically apply.
\end{remark}

\subsection{Combined implication}

For independently redrawn grids, the preceding theorems imply a
constant times the maximum of
\begin{equation}
 \min\{1,H^{-1}\},\qquad
 N_{\rm time}^{-2\alpha},\qquad
 \min\{1,S^{-2\alpha/(2\alpha+1)}\},
 \label{lower:combined-orders}
\end{equation}
with the last term interpreted as zero when $S=\infty$.
The maximum can be replaced by a sum at the cost of a factor three:
one may use constants $1/36864$ for covariance loss and $1/9216$
for projector loss. For a common shared random grid, replace
$N_{\rm time}^{-2\alpha}$ by $p^{-2\alpha}$.
These are lower bounds within the same parameter class.
Their combination alone does not establish a matching sparse-design
minimax rate, and the one-time nonidentifiability bound remains a
separate, stronger conclusion when every $p_j=1$.
\section{Interpretation and limits of the combined results}\label{sec:v2-discussion}
\subsection{Which effective sample size is justified?}
In the noiseless experiment, the exact scalar-pooling oracle uses the actual quadratic spectral quantities $b_j=\tr(A_j^2)$. Its stochastic risk is proportional to
\[
\left(\sum_j\frac{n_j}{b_j}\right)^{-1}.
\]
The minimax result instead fixes a class $b_j\leq1/k_j$ and is governed by $M=\sum_jn_jk_j$. These are different statements. The former is a pointwise oracle identity, the latter a uniform decision-theoretic result. The pilot procedure provides a feasible comparison with the pointwise oracle when each group supplies the stated pilot observations; it does not prove that the oracle variance is a pointwise minimax lower bound at every channel spectrum.

If the channel matrices were known and there were no measurement noise, whitening their positive eigenspaces would yield $\operatorname{rank}(A_j)$ independent copies per array, regardless of how dispersed their nonzero eigenvalues are. Thus $1/\tr(A_j^2)$ is not a universal information count across different assumptions about nuisance parameters. Our lower bounds concern unknown channel factors in the explicitly specified class. They are compatible with improvements by likelihood or spectral weighting at particular covariance matrices.

With measurement noise and a known finite functional span, the uniform index becomes $H=\sum_jn_j/g_j$. The lower proof explains why both endpoint channel spectra matter. A rank-$k_j$ flat spectrum produces the noiseless effective-channel obstruction. A rank-$q_j$ flat spectrum spreads the fixed signal energy across more noisy coordinates and can be harder when noise is large. Each group can have a different harder endpoint within this flat-spectrum subfamily. The harmonic combination of their contributions determines how much the groups help collectively.

Each two-point rotation in the finite-basis proof keeps all $A_j$ fixed between its two hypotheses. The uniform lower bound therefore remains valid if those channel matrices are revealed to the estimator. Together with our feasible upper bound, this shows that ignorance of the channel matrices carries no additional minimax order cost over this class at fixed functional dimension. This statement concerns the worst case over the class; it does not assert equal efficiency at every individual covariance. The scalar-energy nuisance path has a different purpose: it varies the channel spectrum together with the common energy and makes that local masking mechanism explicit.

Adding an independent group cannot worsen the minimax information index: its contribution to $H$ is nonnegative, and an estimator can ignore it. Sample-count or noiseless-channel weights can nevertheless perform poorly after adding a noisy group. The oracle and learned weights address that estimator-level issue.

\subsection{Total energy, per-channel energy and group amplitudes}
The adverse large-$q$ regime holds total latent energy fixed through $\tr A=1$. It must not be interpreted as a general claim that observing more equally informative channels is harmful. With known group amplitudes $s_j>0$ and signal covariance $s_jA_j\otimes C$, dividing group $j$ by $\sqrt{s_j}$ gives exactly the studied model with coefficient noise $\nu_j/s_j$. The corresponding class index is
\[
g_j(s_j)=\frac1{k_j}+\frac{\nu_j}{s_j}
           +q_j\left(\frac{\nu_j}{s_j}\right)^2.
\]
For isotropic channels with fixed per-channel energy, $k_j=q_j$ and $s_j=q_j$, so $g_j(s_j)=(1+\nu_j+\nu_j^2)/q_j$. The information then increases linearly with the channel count. For unknown amplitudes bounded above and away from zero, Theorem~\ref{v2:thm:amplitudes} proves a matching finite-basis rate for the normalized common covariance by stabilizing the trace of the pooled estimate. That theorem does not cover amplitudes growing with the channel count. Exact learned-weight optimality for the resulting ratio estimator and a general noisy functional extension remain separate questions.

\subsection{Scope after adding random designs}
The common regular and shared-random designs now have matched noiseless
rates. The latter is a statement about joint expected risk over the grid
and arrays, with lower alternatives fixed before drawing times. Fresh
grids have explicit square and Haar-mask upper bounds, matched dense
regimes and a fixed-sparse positive-noise comparison with a logarithmic
gap. The one-time obstruction is a statement about the whole specified
class, not an assertion that no smaller structured family can be
identified from its diagonal.

The general noisy regular-grid Holder rate, general heterogeneous sparse
rates, sparse noiseless rates, the shared-grid noisy match, sharp density
transitions and removal or necessity of the sparse logarithm remain
unresolved here. Noisy raw-variance proxies do not become general
minimax formulas merely by minimizing them in resolution.

The certified independent-pilot theorem is restricted to Gaussian
coefficient statistics and deterministic reconstruction. It is not
asserted for random-design mixtures. The noise variances and process
means are supplied as stated; estimation of an unknown mean or noise
variance requires extra analysis. Informative sampling, asynchronous
channels, dependent arrays, approximate common-factor separability,
unknown-smoothness adaptation and growing known-span dimension are not
silently covered. A shared covariance factor also does not make
multiple resolutions of the same observations independent groups.

Random-design covariance and FPCA already have a substantial literature
\citep{Cai2026,Wang2025,Golovkine2025}. The present statements concern their
specified expected HS loss, channel class and mean-square increment
assumption. The literature comparison is targeted, not an exhaustive
priority certification.
\par
\clearpage
\phantomsection
\addcontentsline{toc}{section}{References}

\end{document}